\documentclass[11pt,a4paper,leqno]{amsart}
\usepackage[T1]{fontenc}
\usepackage{lmodern}
\usepackage{amsmath,amssymb,amsthm,mathrsfs,mathtools}
\usepackage[a4paper,margin=1in,bindingoffset=0mm]{geometry}
\usepackage{microtype}
\usepackage{etoolbox}
\usepackage{enumitem}
\usepackage[nocompress]{cite}
\usepackage{xcolor}
\usepackage{hyperref}
\newcommand{\revise}[1]{\begingroup\color{black}\hypersetup{linkcolor=black}#1\endgroup}
\newif\ifShowOmegaMarks
\definecolor{OmegaHighlight}{RGB}{255,234,119}
\newcommand{\OmegaMark}[1]{\ifShowOmegaMarks\mathpalette\OmegaMarkedMath{#1}\else#1\fi}
\newcommand{\OmegaMarkedMath}[2]{%
  \begingroup
  \setlength{\fboxsep}{0.75pt}%
  \smash{\rlap{\kern-0.75pt\colorbox{OmegaHighlight}{\phantom{$\mathsurround=0pt#1#2$}}}}%
  #2\endgroup}
\newif\ifShowRevisionMarks
\ifShowRevisionMarks
  \newcommand{\Revision}[1]{\begingroup\color{red}%
    \hypersetup{linkcolor=red,citecolor=red}#1\endgroup}
\else
  \newcommand{\Revision}[1]{#1}
\fi
\newtheorem{theorem}{Theorem}[section]
\newtheorem{lemma}[theorem]{Lemma}
\newtheorem{proposition}[theorem]{Proposition}

\theoremstyle{definition}

\theoremstyle{remark}
\newtheorem{remark}[theorem]{Remark}
\numberwithin{equation}{section}

\allowdisplaybreaks[4]
\newcommand{\R}{\mathbb R}
\newcommand{\dd}{\,\mathrm d}
\newcommand{\eps}{\varepsilon}

\DeclareMicrotypeSet[expansion]{TOneText}{encoding=T1,family={rm*,sf*}}
\UseMicrotypeSet[expansion]{TOneText}
\newcommand{\T}{\mathbb T}
\newcommand{\mix}{L^1_{x_1}L^2_{x_2}}
\newcommand{\p}{\partial}
\newcommand{\wh}{\widehat}
\newcommand{\Lin}{\mathrm L}
\newcommand{\diver}{\operatorname{div}}
\newcommand{\supp}{\operatorname{supp}}

\title[Optimal decay for the 2D Boussinesq system]{%
Optimal Decay Rates for the 2D Boussinesq System with Vertical Viscosity
and Horizontal Thermal Diffusion}
\author[L. Du]{Lili Du}
\address{School of Mathematics, Sichuan University, Chengdu, China}
\email{dulili@scu.edu.cn}
\author[D. Li]{Dan Li}
\address{Faculty of Science, Kunming University of Science and Technology, Kunming, China}
\email{20250089@kust.edu.cn}
\author[M. Wan]{Mengru Wan}
\address{School of Mathematics, Sichuan University, Chengdu, China}
\email{wanmengru@stu.scu.edu.cn}
\subjclass{35B40, 35B35, 35Q35, 76D03}

\keywords{Boussinesq system, hydrostatic equilibrium, partial dissipation,
asymptotic stability, optimal decay rates}
\date{}
\hypersetup{
  colorlinks=true,
  linkcolor=blue,
  citecolor=blue,
  urlcolor=blue,
  pdfborder={0 0 0},
  pdftitle={Optimal Decay Rates for the 2D Boussinesq System with Vertical Viscosity and Horizontal Thermal Diffusion},
  pdfauthor={Lili Du, Dan Li, Mengru Wan},
  pdfsubject={Decay near hydrostatic equilibrium for the two-dimensional Boussinesq system with vertical viscosity and horizontal thermal diffusion},
  pdfkeywords={Boussinesq system, hydrostatic equilibrium, partial dissipation, asymptotic stability, optimal decay rates}
}

\begin{document}
\begin{abstract}
We investigate the two-dimensional Boussinesq system with vertical viscosity and horizontal thermal diffusion on the whole space. For sufficiently small initial perturbations in
$H^2(\R^2)\cap L^1_{x_1}L^2_{x_2}(\R^2)$,
we establish the optimal \(L^2\) decay rate \((1+t)^{-\frac14}\), which answers the open question of explicit nonlinear decay raised by
Ben Said, Pandey and Wu~\textit{[Indiana Univ. Math. J.,
71 (2022)]}.
Furthermore, we determine the optimal \(L^2\) decay rates for all first-order spatial derivatives of the velocity and temperature.
The key step is to control the contribution of \(\partial_2(u_2\theta)\) in the absence of vertical thermal diffusion. The main novelty in this paper is the
vertical frequency decomposition of $u_2\theta$, through which we recover
a horizontal derivative by exploiting incompressibility
and the velocity--temperature coupling.
\end{abstract}
\maketitle
\setcounter{tocdepth}{3}
\begingroup
\vspace{-1.15\baselineskip}
\small
\setlength{\baselineskip}{11.45pt}
\tableofcontents
\endgroup

\section{Introduction}\label{sec:introduction}
\subsection{Background and motivation}\label{sec:motivation}
The Boussinesq system governs buoyancy-driven fluid motion,
coupling the incompressible Navier--Stokes equations with a
convection-diffusion equation for the temperature.
In geophysical fluid dynamics, this model is fundamental
to the study of atmospheric and oceanic circulation, as well as
Rayleigh--B\'enard convection~\cite{Majda2003,Pedlosky1987,TaoEtAl2020,Vallis2017}.
In stably stratified regimes, the coupling between velocity
and temperature generates internal gravity waves~\cite{Buhler2014,WuYanZhu2026}.
\Revision{In many large-scale geophysical flows, physical dissipation is strongly anisotropic.
Viscosity or thermal diffusion in one direction may be negligible compared with
that in the other}~\cite{DanchinPaicu2011}.
This motivates the study of Boussinesq systems
with partial dissipation~\cite{AdhikariEtAl2016,CaoWu2013,Chae2006,HouLi2005,LariosEtAl2013,LiTiti2016,Wu2016Survey}.

This paper considers the following two-dimensional
Boussinesq system with vertical viscosity and horizontal
thermal diffusion
\begin{equation}\label{eq:original-system}
\begin{cases}
 \p_t U+U\cdot\nabla U+\nabla P=\nu\p_2^2U+\Theta e_2,\\
 \p_t\Theta+U\cdot\nabla\Theta=\eta\p_1^2\Theta,\\
 \nabla\cdot U=0,
\end{cases}
\qquad x\in\R^2,\quad t>0.
\end{equation}
Here $U=(U_1,U_2)$, $P$ and $\Theta$ denote the velocity, pressure
and temperature, respectively. The constants $\nu>0$ and $\eta>0$
are the vertical viscosity and horizontal thermal diffusivity, respectively.
For notational convenience, we write $e_2=(0,1)$ and \(\displaystyle \partial_j^k=\frac{\partial^k}{\partial x_j^k}\) for \(j,k=1,2\).

The system \eqref{eq:original-system} admits the hydrostatic equilibrium
\[
 (U,\Theta,P)=\left(0,x_2,\frac{1}{2}x_2^2\right).
\]
The perturbation
\[
 u=U,\qquad
 \theta=\Theta-x_2,\qquad
 p=P-\frac{1}{2}x_2^2
\]
satisfies
\begin{equation}\label{eq:system}
\begin{cases}
 \p_tu+u\cdot\nabla u+\nabla p=\nu\p_2^2u+\theta e_2,\\
 \p_t\theta+u\cdot\nabla\theta+u_2=\eta\p_1^2\theta,\\
 \nabla\cdot u=0,\\
 (u,\theta)|_{t=0}=(u_0,\theta_0).
\end{cases}
\end{equation}
Compared with~\eqref{eq:original-system}, the perturbation
system~\eqref{eq:system} contains an additional term $u_2$
in the temperature equation. In the $L^2$ energy estimate, the terms
arising from $u_2$ and the buoyancy force $\theta e_2$ cancel.

Our study is motivated by the work of Ben Said, Pandey and
Wu~\cite{BenSaidPandeyWu2022}, who
\Revision{first established the global $H^2$ stability of the hydrostatic
equilibrium on $\R^2$.
The main difficulty in proving this stability result lies in
controlling the nonlinear terms in the absence of horizontal
viscosity and vertical thermal diffusion.}
In particular, the $H^2$ energy estimates require a space-time $L^2$
bound on $\p_1u_2$, which vertical viscosity alone does not provide.
\Revision{An elegant idea in~\cite{BenSaidPandeyWu2022} was to derive
this bound by making use of the following identity obtained
from the temperature equation
\[
\p_1u_2
=-\p_t\p_1\theta
-\p_1(u\cdot\nabla\theta)
+\eta\p_1^3\theta.
\]
This additional bound allows one to close the $H^2$ energy
estimates. As a result, for sufficiently small initial data
in $H^2(\R^2)$ with divergence-free initial velocity,
system~\eqref{eq:system} admits a unique global solution
$(u,\theta)$ satisfying}
\begin{equation}\label{eq:stability}
 \sup_{t\ge0}\|(u,\theta)(t)\|_{H^2}^2
 +\int_0^\infty\left(
 \|\p_2u\|_{H^2}^2+\|\p_1\theta\|_{H^2}^2
 +\|\nabla u\|_{L^2}^2\right)\dd t
 \le C\|(u_0,\theta_0)\|_{H^2}^2,
\end{equation}
where $C$ depends only on $\nu$ and $\eta$.

Estimate~\eqref{eq:stability} shows that small perturbations
remain uniformly small for all time.
As suggested by the analysis of Ben Said, Pandey and
Wu~\cite{BenSaidPandeyWu2022}, a natural question is how
much stabilization the coupling between the velocity and
temperature can provide.
More precisely, do small perturbations decay to zero
in $L^2(\R^2)$ as $t\to\infty$? If so, at what rate?

As a first step towards answering these questions,
Ben Said, Pandey and
Wu~\cite{BenSaidPandeyWu2022}
investigated the large-time behavior of solutions to the
linearized system. They obtained explicit $\dot H^s$ estimates
under anisotropic negative Sobolev assumptions and established
exponential $H^1$ decay for Fourier modes supported away
from both coordinate axes. However, for the nonlinear system, they pointed out~\cite[p.~2615]{BenSaidPandeyWu2022},
\begin{quote}
\itshape
``Assessing the explicit decay rates for the nonlinear system (1.2)
is a difficult problem.''\footnote{System~(1.2)
in~\cite{BenSaidPandeyWu2022} coincides with~\eqref{eq:system}.}
\end{quote}

\Revision{Subsequently, O.~Ben Said and M.~Ben
Said~\cite{BenSaid2025} studied the decay problem for
the nonlinear system~\eqref{eq:system} on the horizontally
periodic domain $\T\times\R$.
This domain allows one to decompose a function into
its horizontal average and its oscillatory part.
More precisely, for $f=u$ and $\theta$, write}
\[
 \Revision{f=\bar f+\widetilde f,\qquad
 \bar f(x_2,t)=\int_0^1 f(x_1,x_2,t)\dd x_1.}
\]
\Revision{A key property of this decomposition is that the
oscillatory part $\widetilde f$, having zero horizontal
mean, satisfies the Poincar\'e inequality}
\[
 \Revision{\|\widetilde f\|_{L^2(\T\times\R)}
 \le C\|\p_1 f\|_{L^2(\T\times\R)}.}
\]
Taking advantage of this property and the coupling
between the velocity and temperature equations,
the authors in \cite{BenSaid2025} established, for sufficiently small
$H^2$ initial data,
\[
 \Revision{\|(\widetilde u,\widetilde\theta)(t)\|_{H^1(\T\times\R)}
 \le C(1+t)^{-\frac{1}{2}}.}
\]
On $\R^2$, the corresponding Poincar\'e inequality
fails since the horizontal frequencies can be
arbitrarily close to zero.
As O.~Ben Said and M.~Ben Said pointed out
in~\cite[p.~5]{BenSaid2025},
\begin{quote}
\itshape
\Revision{``However, the large time behaviour of the solution
in $\R^2$ remains a mystery.''}
\end{quote}

\Revision{More recently, Zhou and Wu~\cite{ZhouWu2026} made progress on this problem by reducing the
question of algebraic $L^2$ decay to an estimate
on a suitable region of Fourier space.
More precisely, for any fixed $\beta>0$ and sufficiently
small $H^2$ initial data,}
\[
 \Revision{\|(u,\theta)(t)\|_{L^2(\R^2)}\le C(1+t)^{-\beta}}
\]
if and only if
\[
\|(\wh u,\wh\theta)(t)\|_{L^2(\Omega_Z)}\le C(1+t)^{-\beta},
\]
\Revision{where $\wh u$ and $\wh\theta$ denote the spatial Fourier
transforms of $u$ and $\theta$, respectively, and
$\Omega_Z$ is the frequency region in
\cite[eq.~(1.12)]{ZhouWu2026}, rescaled to our Fourier convention.}
\enlargethispage{1.15\baselineskip}

\Revision{As Zhou and Wu pointed out in~\cite[p.~7]{ZhouWu2026}, ``no effective
approach is available'' for obtaining decay rates in such partially
dissipated systems. The criterion in \cite{ZhouWu2026} still requires information about
the solution at positive times. It remained open how to derive explicit decay rates
for the nonlinear system~\eqref{eq:system} on $\R^2$
from the initial data alone.}

\Revision{The main difficulty is to control the vertical transport term
$\p_2(u_2\theta)$. In the absence of vertical thermal diffusion,
the stability estimate~\eqref{eq:stability} gives no space-time
$L^2$ bound on $\p_2\theta$.}

In this paper, we overcome this difficulty and resolve the
problem of deriving explicit decay rates for the nonlinear
system~\eqref{eq:system} on $\R^2$.
For initial data sufficiently small in
$H^2(\R^2)\cap\mix(\R^2)$, we establish the optimal
$L^2$ decay rates for the solution $(u,\theta)$
of~\eqref{eq:system} and its first-order spatial derivatives. The main novelty of our proof is a vertical frequency
decomposition of $u_2\theta$ with a cutoff adapted to each
dyadic time scale. This decomposition allows us to recover
a horizontal derivative and avoid a logarithmic loss.
We further establish matching lower bounds for the nonlinear
system, thereby proving the optimality of the decay rates.

\subsection{Previous results on stability and decay analysis}
We briefly review the literature on the stability and large-time behavior of solutions for the
2D Boussinesq system with partial dissipation.
With full viscosity and thermal diffusion, the energy
identity controls both $\nabla u$ and $\nabla\theta$
in space-time $L^2$. On bounded domains with suitable
boundary conditions, the Poincar\'e inequality then
yields exponential $L^2$ decay of the perturbation
~\cite{DoeringEtAl2018}.

In the absence of thermal diffusion, the velocity field may decay to zero while a nontrivial temperature perturbation persists. A striking result of Doering et al.~\cite{DoeringEtAl2018}
is that hydrostatic balance is restored even for arbitrarily
large perturbations of a stably stratified affine temperature
profile. On a class of bounded domains with stress-free
boundary conditions, they proved that $u\to0$ in $H^1$
and $\nabla p-\theta e_2\to0$ in $H^{-1}$.
On $\T^2$, Tao et al.~\cite{TaoEtAl2020} studied the limiting
behavior of $\theta$ itself. Under suitable assumptions on the
initial data, they proved that $\theta$ converges to a function
of $x_2$ alone for the linearized system, and that each Fourier
mode of $\theta$ with nonzero horizontal frequency tends to zero
for the nonlinear system. For $d\geq 2$, Jang and Kim~\cite{JangKim2023}
considered the horizontally periodic strip
$\T^{d-1}\times[-1,1]$ with stress-free boundary conditions.
They derived explicit algebraic rates for the decay of $u$ and for the convergence of $\theta$ to a vertical profile in Sobolev norms. These decay exponents for the temperature fluctuation and the vertical velocity are optimal in the linearized setting. On the infinite strip $\mathbb{R}\times(0,1)$, the only vertical profile in $L^2$ is zero. Under slip boundary conditions, Dong and Sun~\cite{DongSun2022} proved that $\|\theta(t)\|_{H^4}\Revision{\le C(1+t)^{-\frac{1}{4}}}$ and $\|\partial_1\theta(t)\|_{H^2}\Revision{\le C(1+t)^{-\frac{3}{4}}}$ for small initial vorticity and temperature perturbation satisfying suitable regularity, integrability, and compatibility conditions.

The faster decay of horizontal derivatives persists when
viscosity is replaced by linear velocity damping.
This phenomenon was established on $\R^2$
in~\cite{BianchiniNatalini2021}. For the same system,
asymptotic stability was proved on $\T\times[-1,1]$
in~\cite{CastroEtAl2019}. On $\T\times\R$, sufficiently
strong damping ensures stability and convergence of the
buoyancy perturbation to a vertical profile
in $L^2$~\cite{BianchiniConti2026}.
In the complementary case of full thermal diffusion
without viscosity, global $H^1$ stability estimates
for weak solutions on $\R^2$ and $L^p$ decay of the
temperature perturbation for $2<p<\infty$ were
established in~\cite{Ma2022}.

We next review results on systems with partial viscosity and either thermal damping or partial thermal diffusion.
For the Boussinesq system with horizontal viscosity
and linear thermal damping on $\T\times\R$, global
$H^2$ stability and exponential $H^1$ decay of the
velocity and temperature fluctuations were established
for small $H^2$ data~\cite{XuTan2024}. When horizontal viscosity is replaced by vertical
viscosity, stability and algebraic decay on
$\T\times[0,1]$ were established in~\cite{ChenLi2022}. For the same system on $\R^2$, global $H^2$ stability was
established in~\cite{LaiWuZhong2021}.
Under the additional assumption that
$\p_2^2\nabla u_0\in L^2$, both $\nabla u$ and
$\nabla\theta$ decay in $L^2$ at the rate
$(1+t)^{-\frac{1}{2}}$.
For small $H^2\cap L^1$ data, Lai et al.~\cite{LaiWuXuZhangZhong2021}
obtained the same rate for $(u,\theta)$ itself, matching the
$L^1$--$L^2$ decay rate of the two-dimensional heat equation
despite the absence of horizontal viscosity.
For stability and decay on $\R^2$ with thermal damping
and the viscous term $\nu(\p_2^2u_1,\p_1^2u_2)$,
see~\cite{ChenLi2025}.

With horizontal thermal diffusion in place of thermal damping,
viscosity acting on a single velocity component can suffice for
stability. For the 2D Boussinesq
system with horizontal dissipation only in $u_1$
and $\theta$, the global stability and algebraic decay of the velocity
and temperature fluctuations were established for small $H^2$
data on the mixed domain $\T\times\R$ \cite{WanChen2023}. Both fluctuations decay
exponentially in $H^1$ for small $H^3$ data~\cite{Yu2026}.
The same exponential decay holds if the viscous term
is replaced by $(0,\nu\Delta u_2)$~\cite{ZhangLiSun2026}.
On $\T^2$, Lin et al.~\cite{LinEtAl2025} studied the
Boussinesq system with vertical dissipation only in
$u_2$ and $\theta$. For small $H^2$ data satisfying
suitable symmetry conditions, they established global
$H^2$ stability and exponential $H^1$ decay of the
fluctuations about the vertical averages. To our knowledge, the global stability of the hydrostatic
equilibrium under small $H^2(\R^2)$ perturbations has
yet to be established for the two systems studied
in~\cite{WanChen2023,LinEtAl2025}. Since $\p_1u_1=-\p_2u_2$, the viscous terms
$\nu(\p_1^2u_1,0)$ and $\nu(0,\p_2^2u_2)$
give rise to the same dissipation.
The other two derivatives, $\p_2u_1$ and $\p_1u_2$,
together control the full velocity gradient in $L^2$.
For the Boussinesq system  with
$\nu(\p_2^2u_1,\p_1^2u_2)$ and $\eta\p_1^2\theta$ on $\R^2$,
global stability for small perturbations has been
established in $H^1$~\cite{JiEtAl2019},
$H^2$~\cite{ChenLiu2022,WeiLi2021} and
$H^3$~\cite{QiuWang2025}. Chen and Liu~\cite{ChenLiu2022} further showed that
$\p_2u_1$, $\p_1u_2$ and $\p_1\theta$ decay to zero in $L^2$.
Kang, Lee and Nguyen~\cite{KangLeeNguyen2024} proved decay of the
full gradient for either direction of thermal diffusion.
More generally, for each integer $k\ge2$, they established
global $H^k$ stability and decay in $\dot H^{k-1}$ for small
$H^k$ data.

When both viscosity and thermal diffusion act only
in the horizontal direction, the viscous dissipation
no longer controls $\p_2u_1$. On $\T\times\R$,
Dong et al.~\cite{DongEtAl2021} established global
$H^2$ stability for small $H^2$ data and showed
that the velocity and temperature approach their
respective horizontal averages exponentially in $H^1$.
On $\R^2$, where the horizontal Poincar\'e inequality fails, \cite{WuYanZhu2026} established global stability
and componentwise decay for small data in $H^k\cap W^{3,1}$,
$k\ge14$. Their key insight was that the dispersive decay of
internal gravity waves provides the extra time integrability
needed to close the energy estimates.

The two cases in which viscosity and thermal diffusion act
in different directions are of particular interest to us. For horizontal viscosity
and vertical thermal diffusion, Adhikari et
al.~\cite{AdhikariEtAl2022} exploited the horizontal
periodicity of $\T\times\R$ to establish global $H^2$
stability and algebraic $H^1$ decay of the fluctuations
for small $H^2$ data. The passage to $\T^2$ introduces
a further difficulty. The vertical average of $\theta$
may depend on $x_1$ even when the spatial mean vanishes,
and vertical diffusion leaves this average undamped.
\cite{GaoWuZheng2026} obtained a
space-time $L^2$ bound on its horizontal derivative
and proved global stability for small mean-zero $H^2$
data. To the best of our knowledge, the corresponding
global $H^2$ stability problem on $\R^2$ remains open.

Interchanging the directions of viscosity and thermal
diffusion gives~\eqref{eq:system}. As observed
in~\cite{AdhikariEtAl2022}, the additional regularity
arising from the buoyancy coupling is in the horizontal
direction. It thus complements the vertical viscosity
in~\eqref{eq:system}, whereas in the preceding case
it does not supply the missing vertical regularity.
On $\T\times\R$, global $H^2$ stability and algebraic
$H^1$ decay of the fluctuations were established
in~\cite{MaLiLiu2022} and~\cite{BenSaid2025},
respectively.
\Revision{On $\R^2$, Ben Said, Pandey and Wu~\cite{BenSaidPandeyWu2022}
exploited the additional horizontal regularity to establish
the global $H^2$ stability estimate~\eqref{eq:stability} on which our analysis rests. More recently, Zhou and Wu~\cite{ZhouWu2026}
established a Fourier criterion for algebraic $L^2$ decay.}

To derive an explicit $L^2$ decay rate for the solution
$(u,\theta)$ of~\eqref{eq:system} from the initial data alone,
we follow the approach suggested in~\cite{BenSaidPandeyWu2022}
and combine Duhamel's formula with the decay estimates for
the linearized system. The lack of horizontal viscosity and
vertical thermal diffusion makes it difficult to close the
resulting bootstrap argument.
For initial data sufficiently small in both $H^2$ and $\mix$,
we close this argument without assuming any decay of the
first derivatives.
\subsection{Main results}
\leavevmode\par

\noindent\textit{Notation.}
Throughout this paper, $x=(x_1,x_2)$ and $\xi=(\xi_1,\xi_2)$
denote the spatial and Fourier variables, respectively.
Let $L^2=L^2(\R^2)$ and $H^s=H^s(\R^2)$ with $H^0=L^2$.
We write $(u,\theta)$ for the velocity and temperature
perturbations and use the notation
\[
 \|(u,\theta)\|_{H^s}^2
 :=\|u\|_{H^s}^2+\|\theta\|_{H^s}^2,
 \qquad s\geq0.
\]

For $a,b\geq0$, we write $a\approx b$ if
$C^{-1}b\leq a\leq Cb$ for some constant $C\geq1$.

The mixed norm and the Fourier transform are defined by
\[
 \|f\|_{\mix}
 =\int_\R\left(\int_\R |f(x_1,x_2)|^2\dd x_2
 \right)^{\frac{1}{2}}\dd x_1,
\]
\[
 \wh f(\xi)=\mathcal F[f](\xi)
 =\int_{\R^2}e^{-ix\cdot\xi}f(x)\dd x.
\]
The partial Fourier transforms with respect to
$x_1$ and $x_2$ are defined by
\[
\begin{aligned}
 \mathcal F_{x_1}[f](\xi_1,x_2)
 &=\int_\R e^{-ix_1\xi_1}f(x_1,x_2)\dd x_1,\\
 \mathcal F_{x_2}[f](x_1,\xi_2)
 &=\int_\R e^{-ix_2\xi_2}f(x_1,x_2)\dd x_2,
\end{aligned}
\]
respectively.

The regions of low and high horizontal frequencies are defined by
\[
\OmegaMark{\Omega=\{\xi\in\mathbb{R}^2:|\xi_1|\leq1\}},
\qquad
\Omega^c=\{\xi\in\mathbb{R}^2:|\xi_1|>1\},
\]
respectively.

We are now ready to state our main result.
\begin{theorem}\label{thm:main}
Let $\nu,\eta>0$. There exist positive constants $\eps_0$ and $C$,
depending only on $\nu$ and $\eta$, such that the following assertions hold.

\smallskip
\noindent\textup{(i) Upper bounds.} If $(u_0,\theta_0)\in H^2\cap\mix$
satisfies $\nabla\cdot u_0=0$ and
\begin{equation}\label{eq:small}
 \eps:=\|(u_0,\theta_0)\|_{H^2}
          +\|(u_0,\theta_0)\|_{\mix}\le\eps_0,
\end{equation}
then the unique global solution $(u,\theta)$ of~\eqref{eq:system}
given by~\cite[Theorem~1.4]{BenSaidPandeyWu2022} satisfies, for every $t\ge0$,
\begin{align}
 &\|(u,\theta)(t)\|_{L^2}
 \le\thickspace C\eps(1+t)^{-\frac{1}{4}},\label{eq:l2upper}\\
 &{\|\p_1\theta(t)\|_{L^2}\le\thickspace C\eps(1+t)^{-\frac{3}{4}},\qquad
 \|\p_2u(t)\|_{L^2}\le\thickspace C\eps(1+t)^{-\frac{3}{4}},}\label{eq:sharpderivatives}\\
 &\|\p_1u(t)\|_{L^2}
 \le\thickspace C\eps(1+t)^{-\frac{1}{2}},\qquad
 \|\p_2\theta(t)\|_{L^2}\le C\eps(1+t)^{-\frac{1}{8}}.\label{eq:upper}
\end{align}
\noindent\textup{(ii) Matching lower bounds for fixed initial data.}
If the initial data in \textup{(i)} further satisfy
\begin{equation}\label{eq:trace}
 0<\varepsilon^2
 \leq \varepsilon_0
 \left(\int_{1\leq|\xi_2|\leq 2}
 |\widehat\theta_0(0,\xi_2)|^2\,\mathrm d\xi_2
 \right)^{\frac{1}{2}},
\end{equation}
then there exist positive constants $c$ and $t_0$,
depending on the initial data, such that for all $t\geq t_0$,
\begin{equation}\label{eq:lower}
\begin{aligned}[t]
 &\|\theta(t)\|_{L^2}
 \geq\thickspace c(1+t)^{-\frac{1}{4}},\quad
 &\|\partial_1\theta(t)\|_{L^2}
 \geq\thickspace c(1+t)^{-\frac{3}{4}},\quad
 &\|\partial_2u(t)\|_{L^2}
 \geq\thickspace c(1+t)^{-\frac{3}{4}}.
\end{aligned}
\end{equation}

\noindent\textup{(iii) Matching lower bounds for $T$-dependent initial data.}
Fix $0<\eps\le\eps_0$. For each $T\ge T_0$, there exist
Schwartz initial data $(u_0,\theta_0)$ satisfying the
assumptions in \textup{(i)} with this value of $\eps$
such that the corresponding solution satisfies,
for all $t\in[T,2T]$,
\begin{equation}\label{eq:uniform}
 \|\p_1u(t)\|_{L^2}\ge c\eps T^{-\frac{1}{2}},\qquad
 \|\p_2\theta(t)\|_{L^2}\ge c\eps T^{-\frac{1}{8}},
\end{equation}
where $c>0$ and $T_0\ge1$ depend only on $\nu$ and $\eta$.
\end{theorem}
\begin{remark}
Theorem~\ref{thm:main} resolves the open problem raised
in~\cite{BenSaidPandeyWu2022} and subsequently emphasized
in~\cite{BenSaid2025} concerning explicit decay rates for
solutions of the nonlinear system~\eqref{eq:system} on $\R^2$.
More precisely, the optimal \(L^2\) decay rates are \((1+t)^{-\frac14}\) for \((u,\theta)\), \((1+t)^{-\frac34}\) for both \(\partial_1\theta\) and \(\partial_2u\), \((1+t)^{-\frac12}\) for \(\partial_1u\), and \((1+t)^{-\frac18}\) for \(\partial_2\theta\).

A major difficulty in establishing such decay estimates
is to control the nonlinear term $\p_2(u_2\theta)$
in the absence of vertical thermal diffusion.
To overcome this difficulty, we introduce a novel vertical
frequency decomposition of $u_2\theta$, which allows us
to recover a horizontal derivative by exploiting
incompressibility and the coupling between the velocity
and temperature.
\end{remark}
\begin{remark}
\Revision{The decay behavior on $\mathbb{R}^2$ differs from that
on the horizontally periodic domain $\mathbb{T}\times\mathbb{R}$.
In the periodic setting, it follows from~\cite{BenSaid2025}
that the oscillatory part $(\widetilde u,\widetilde\theta)$
decays in $L^2$ at least as fast as $(1+t)^{-\frac{1}{2}}$.
On $\mathbb{R}^2$, however, the optimal $L^2$ decay rate
for the full perturbation $(u,\theta)$ is
$(1+t)^{-\frac{1}{4}}$.
The slower decay on $\mathbb{R}^2$ is due to the presence
of horizontal Fourier modes with arbitrarily small nonzero
frequencies, which are absent from the oscillatory part on
$\mathbb{T}\times\mathbb{R}$.
Indeed, the oscillatory part contains only nonzero
horizontal Fourier modes, whose frequencies are bounded
away from zero by periodicity.}
\end{remark}
\begin{remark}
It should be noted that
the decay rate in~\eqref{eq:l2upper} is slower than that obtained by
Ben Said, Pandey and Wu~\cite{BenSaidPandeyWu2022} for the linearized temperature because~\eqref{eq:small} allows for more general low-frequency behavior of the initial data. For example, if
\[
 u_0=0,\qquad
 \frac{\wh\theta_0}{|\xi_j|^2}\in L^2(\R^2),\qquad
 \frac{\wh\theta_0}{|\xi|\,|\xi_j|^2}\in L^2(\R^2),
 \qquad j=1,2,
\]
then the estimate in \cite{BenSaidPandeyWu2022} yields
\[
 \|\theta^\Lin(t)\|_{L^2}\le C(1+t)^{-1},\qquad t\ge1,
\]
where $(u^\Lin,\theta^\Lin)$ solves the linearization
of~\eqref{eq:system} with the same initial data $(u_0,\theta_0)$
and $C$ depends on $\theta_0$.
For $\theta_0\in\mix$, the first weighted condition with $j=1$
forces $\wh\theta_0(0,\cdot)=0$.

Our estimate~\eqref{eq:l2upper} does not require the above weighted
conditions. In particular, even with $u_0=0$, one can choose initial
data satisfying~\eqref{eq:small} such that
\[
 \|\wh\theta_0(0,\cdot)\|_{L^2(1\le|\xi_2|\le2)}>0.
\]
For such data, the slow modes near $\xi_1=0$ determine the $L^2$
decay rate of the linearized solution $(u^\Lin,\theta^\Lin)$,
namely $(1+t)^{-\frac{1}{4}}$
(see Subsections~\ref{sec:kernel} and~\ref{sec:decay}).
\end{remark}
\begin{remark}\label{rem:gradient_decay}
\Revision{A direct application of the Gagliardo--Nirenberg
interpolation inequality, together with~\eqref{eq:l2upper}
and~\eqref{eq:stability}, yields
\[
\|\nabla(u,\theta)(t)\|_{L^2}
\leq C\|(u,\theta)(t)\|_{L^2}^{\frac{1}{2}}
\|(u,\theta)(t)\|_{H^2}^{\frac{1}{2}}
\leq C\varepsilon(1+t)^{-\frac{1}{8}}.
\]
The dissipation and coupling in~\eqref{eq:system}
allow us to improve this estimate for all first-order
derivatives except $\partial_2\theta$.
Indeed, since $\partial_2u$ and $\partial_1\theta$
appear in the dissipation terms of the basic energy
identity, their time-averaged estimates benefit directly
from the $L^2$ decay of $(u,\theta)$.
Although horizontal viscosity is absent, incompressibility
gives $\partial_1u_1=-\partial_2u_2$, while the coupling
term $u_2$ in the temperature equation provides additional
control of $\partial_1u_2$.
In contrast, the stability estimate~\eqref{eq:stability}
provides no such bound on $\partial_2\theta$.}
\end{remark}
\begin{remark}\label{rem:derivative-optimality}
The decay exponents in~\eqref{eq:l2upper}--\eqref{eq:upper}
are optimal uniformly over the class of initial data
satisfying~\eqref{eq:small}.
For $\theta$, $\p_1\theta$ and $\p_2u$,
the matching lower bounds in~\eqref{eq:lower} hold
for each fixed initial datum satisfying~\eqref{eq:small}
and~\eqref{eq:trace} and for all sufficiently large times.
For $\p_1u$ and $\p_2\theta$, the matching lower bounds
in~\eqref{eq:uniform} are obtained on $[T,2T]$ by choosing
initial data depending on $T$, with $\eps$ fixed and
the lower bound constant independent of $T$.
\end{remark}
\begin{remark}\label{rem:horizontal}
To establish the optimality of the decay rates
in~\eqref{eq:l2upper} and~\eqref{eq:sharpderivatives}, it suffices
to find a class of initial data satisfying~\eqref{eq:small}
for which the corresponding solutions attain these rates.
Condition~\eqref{eq:trace} identifies such a class.
For the temperature, consider the frequency band $\Omega_t$
introduced in Subsection~\ref{sec:decay}.
For all sufficiently large $t$, we have
\[
\begin{aligned}
 \|\wh\theta(t)\|_{L^2(\Omega_t)}
 &\geq \|\wh{\theta^\Lin}(t)\|_{L^2(\Omega_t)}
 -\|\wh\theta(t)-\wh{\theta^\Lin}(t)\|_{L^2(\Omega_t)}\\
 &\geq \left(
 c\|\wh\theta_0(0,\cdot)\|_{L^2(1\leq|\xi_2|\leq2)}
 -C\eps^2
 \right)(1+t)^{-\frac{1}{4}}.
\end{aligned}
\]
Condition~\eqref{eq:trace} ensures that the coefficient
in parentheses is positive, yielding the lower bound
for $\theta$ in~\eqref{eq:lower}.
A similar argument applies to $\p_1\theta$ and $\p_2u$.
\end{remark}

\subsection{The linearized system and the decay rates}\label{sec:linear}
To understand the role of low horizontal frequencies
and the origin of the decay rates in Theorem~\ref{thm:main},
we examine the linearized system introduced above,
\begin{equation}\label{eq:linear}
 \begin{cases}
  \p_t u^\Lin+\nabla p^\Lin
  =\nu\p_2^2u^\Lin+\theta^\Lin e_2,\\
  \p_t\theta^\Lin+u_2^\Lin=\eta\p_1^2\theta^\Lin,\\
  \nabla\cdot u^\Lin=0,\\
  (u^\Lin,\theta^\Lin)|_{t=0}=(u_0,\theta_0).
 \end{cases}
\end{equation}
Ben Said, Pandey and Wu~\cite[Proposition~1.1]{BenSaidPandeyWu2022}
derived an explicit formula for the solution of~\eqref{eq:linear}.
We use an equivalent Fourier representation in which the
slowly decaying modes are easy to identify.
For $\xi\ne0$, set
\[
 v^\Lin(t,\xi)
 :=\frac{-\xi_2\wh{u_1^\Lin}(t,\xi)
 +\xi_1\wh{u_2^\Lin}(t,\xi)}{|\xi|}.
\]
Since $\nabla\cdot u^\Lin=0$, we have
\[
 \wh{u^\Lin}=\frac{(-\xi_2,\xi_1)}{|\xi|}\,v^\Lin,
 \qquad |v^\Lin|=|\wh{u^\Lin}|.
\]
Projecting the Fourier transform of the velocity equation
onto $\frac{(-\xi_2,\xi_1)}{|\xi|}$ eliminates the pressure and gives
\begin{equation}\label{eq:linear-fourier}
 \p_t\binom{v^\Lin}{\wh{\theta^\Lin}}
 =A(\xi)\binom{v^\Lin}{\wh{\theta^\Lin}},\qquad
 A(\xi)=
 \begin{pmatrix}
  -\nu\xi_2^2 & \frac{\xi_1}{|\xi|}\\[3pt]
  -\frac{\xi_1}{|\xi|} & -\eta\xi_1^2
 \end{pmatrix}.
\end{equation}
Thus
\begin{equation}\label{eq:linear-kernel}
 \binom{v^\Lin(t)}{\wh{\theta^\Lin}(t)}
 =K(t,\xi)\binom{v^\Lin(0)}{\wh\theta_0},\qquad
 K(t,\xi)=e^{tA(\xi)}
 =\begin{pmatrix}
 K_1(t,\xi)&K_2(t,\xi)\\
 K_3(t,\xi)&K_4(t,\xi)
 \end{pmatrix}.
\end{equation}
The eigenvalues of $A(\xi)$ are
\begin{align*}
 \lambda_1(\xi)
 &=-\frac{\nu\xi_2^2+\eta\xi_1^2}{2}
   +\frac{1}{2}\sqrt{(\nu\xi_2^2-\eta\xi_1^2)^2
                     -\frac{4\xi_1^2}{|\xi|^2}},\\
 \lambda_2(\xi)
 &=-\frac{\nu\xi_2^2+\eta\xi_1^2}{2}
   -\frac{1}{2}\sqrt{(\nu\xi_2^2-\eta\xi_1^2)^2
                     -\frac{4\xi_1^2}{|\xi|^2}}.
\end{align*}

At $\xi_1=0$ and $\xi_2\ne0$, the two equations decouple.
The velocity mode decays exponentially, while
$\wh{\theta^\Lin}(t,0,\xi_2)=\wh\theta_0(0,\xi_2)$.
For $1\le|\xi_2|\le2$ and small $|\xi_1|$, the slow eigenvalue
satisfies $-\lambda_1(\xi)\approx\xi_1^2$, as shown in
Subsection~\ref{sec:kernel}. Hence, for sufficiently small $\delta>0$,
\[
 \left(\int_{|\xi_1|\le\delta}|\xi_1|^{2j}
 e^{2t\lambda_1(\xi)}\dd\xi_1\right)^{\frac{1}{2}}
 \approx (1+t)^{-\frac{1}{4}-\frac{j}{2}},
 \qquad j=0,1,\quad 1\le|\xi_2|\le2.
\]
The case $j=0$ explains the exponent $\frac14$ in~\eqref{eq:l2upper}.
For large $t$, the factor $e^{t\lambda_1(\xi)}$ remains of order
one on a horizontal frequency interval of width comparable to
$(1+t)^{-\frac12}$. Taking the $L^2$ norm introduces the square root
of this width, giving $(1+t)^{-\frac14}$.

The same frequencies account for the decay of both
$\p_1\theta$ and $\p_2u$. Indeed, on the eigenspace corresponding
to $\lambda_1$, the first equation in~\eqref{eq:linear-fourier} gives
\[
 (\nu\xi_2^2+\lambda_1)v^\Lin
 =\frac{\xi_1}{|\xi|}\wh{\theta^\Lin},\qquad
 |\wh{\p_2u^\Lin}|\approx|\xi_1|\,|\wh{\theta^\Lin}|
 =|\wh{\p_1\theta^\Lin}|.
\]
Thus both derivatives contribute a factor of $|\xi_1|$.
Taking $j=1$ gives the additional factor $(1+t)^{-\frac12}$
and hence the exponent $\frac34$ in~\eqref{eq:sharpderivatives}.

The two rates in~\eqref{eq:upper} arise from different frequency
ranges. For large $|\xi_1|$, we have
$-\lambda_1(\xi_1,0)\approx(\eta\xi_1^2)^{-1}$.
Velocity modes near $(\pm\sqrt{1+t},0)$ can therefore retain a
fixed fraction of their initial amplitude up to time $t$.
Since $|\xi|^2\approx 1+t$ on this frequency band,
the $H^2$ bound on $u_0$ permits an initial $L^2$
norm of order $\eps (1+t)^{-1}$.
A horizontal
derivative multiplies this by $|\xi_1|\approx\sqrt{1+t}$, giving
$\eps (1+t)^{-\frac12}$.

For $\p_2\theta$, the relevant frequencies are low in the
horizontal direction and high in the vertical direction.
Horizontal diffusion is weak on the band $|\xi_1|\approx (1+t)^{-\frac12}$,
where the $L^2$ norm of $\wh{\theta^\Lin}$ can remain
of order $\eps (1+t)^{-\frac14}$. This is compatible with the $H^2$
bound even at $|\xi_2|\approx (1+t)^{\frac18}$, since
$|\xi_2|^2(1+t)^{-\frac14}\approx1$ there. Differentiation in $x_2$
then gives an $L^2$ norm of order $\eps (1+t)^{-\frac{1}{8}}$ for these modes.
These are the two frequency ranges used in
Subsection~\ref{sec:uniform} to prove~\eqref{eq:uniform}.

\subsection{Scheme of the proof}\label{sec:strategy}
Our proof builds on the global $H^2$ stability theorem
of Ben Said, Pandey and Wu~\cite{BenSaidPandeyWu2022},
which provides the bounds in~\eqref{eq:stability}. As suggested in \cite{BenSaidPandeyWu2022}, we combine Duhamel's formula with a bootstrap argument. The key new idea is to decompose \(u_2\theta\) in vertical frequency with a cutoff adapted to each dyadic time scale, which allows us to recover a horizontal derivative and close the bootstrap without logarithmic loss, assuming decay only for \(\|(u,\theta)(t)\|_{L^2}\).

\smallskip
\noindent\textit{(i) $L^2$ decay of the solution.}
\Revision{For} $\OmegaMark{|\xi_1|\le1}$\Revision{, the kernel bounds} $|K_j(t,\xi)|\le Ce^{-ct\xi_1^2}$, $j=1,2,3,4$,
\Revision{and} $(u_0,\theta_0)\in\mix$
\Revision{give the rate} $(1+t)^{-\frac{1}{4}}$ for the linear terms in Duhamel's formula.
\Revision{For the nonlinear term, the divergence-free condition gives}
\[
u\cdot\nabla\theta
=\p_1(u_1\theta)+\p_2(u_2\theta).
\]
While the horizontal smoothing of $K_4$ allows us to
handle the first term, the second is more delicate.
Indeed, $|\xi_2|$ can be arbitrarily large on this strip,
yet $K_4$ provides no vertical smoothing and
\eqref{eq:stability} gives no space-time $L^2$ bound
on $\p_2\theta$.

Multiplying the temperature equation by $\theta$, we obtain
\[
u_2\theta
=-(\p_t-\eta\p_1^2)\frac{\theta^2}{2}
-\eta(\p_1\theta)^2
-\theta u\cdot\nabla\theta.
\]
\Revision{For the first term, integration} by parts in time against $K_4$
recovers a horizontal derivative in the remaining integral.
Differentiating the last term in $x_2$, however, leads to
$\theta u_2\p_2^2\theta$, while~\eqref{eq:stability}
provides no space-time $L^2$ bound on $\p_2^2\theta$.

We therefore \Revision{split} $u_2$ and $\theta$ into low and high vertical frequencies.
\Revision{For products with a low-frequency factor, we combine the temperature equation
with its low-frequency projection. For the high-high interaction, incompressibility
yields a horizontal derivative. Adapting the vertical cutoff to each dyadic time
scale avoids a logarithmic loss.} The estimates at high horizontal frequencies
\Revision{then close} the bootstrap argument.

\smallskip
\noindent\textit{(ii) Decay of the first derivatives.}
We first estimate $\p_2u$ and $\p_1\theta$.
Applying Duhamel's formula from time $\frac{t}{2}$, we obtain
the desired bound $C\eps (1+t)^{-\frac{3}{4}}$ for the
linear terms in $L^2$ by the kernel estimates
and~\eqref{eq:l2upper}.

The difficulty in dealing with the nonlinear terms
is that we have no a priori decay estimates for the
first derivatives. In particular, to handle
$u\cdot\nabla u$, we need to bound
\[
\int_{\frac{t}{2}}^t
\|\p_1\p_2u(\tau)\|_{L^2}^2\,\dd\tau.
\]
This bound follows from an energy estimate for the
horizontal derivatives, in which we regularize the
test function for the temperature equation in $x_2$.
For $u\cdot\nabla\theta$, we again use the decomposition
of $u_2\theta$ in~(i).

Once~\eqref{eq:sharpderivatives} is established, the
same energy estimate gives the decay of $\p_1u$, while
the decay of $\p_2\theta$ follows by interpolation.

\smallskip
\noindent\textit{(iii) Matching lower bounds for fixed
initial data.}
The proof of~\eqref{eq:l2upper} also yields
\[
 \|\wh\theta(t)-\wh{\theta^\Lin}(t)\|_{\OmegaMark{L^2(\Omega)}}
 \le C\eps^2(1+t)^{-\frac14}.
\]
On the frequency band $|\xi_1|\approx (1+t)^{-\frac12}$,
$1\leq|\xi_2|\leq2$, condition~\eqref{eq:trace}
ensures that the linear term dominates the nonlinear
error for all sufficiently large $t$.
This gives the lower bound for $\theta$ and, with
the additional factor $|\xi_1|$, for $\p_1\theta$.
For $\p_2u$, we compare the linear and nonlinear
velocities on the same band, exploiting the fact
that the coupling coefficient $\frac{|\xi_1|}{|\xi|}$
is of~order~$(1+t)^{-\frac{1}{2}}$.

\smallskip
\noindent\textit{(iv) Matching lower bounds for $T$-dependent initial data.}
For each sufficiently large $T$, we construct initial
data with $\wh u_0$ and $\wh\theta_0$ localized near
the frequencies $(a\sqrt T,0)$ and
$(T^{-\frac12},T^{\frac18})$, respectively, and their
negatives, where $a>0$ is sufficiently large.
By choosing sufficiently narrow Fourier supports,
we control the nonlinear errors and obtain both
lower bounds in~\eqref{eq:uniform} throughout $[T,2T]$.

\subsection{Organization of the paper}\label{sec:organization}
In Section~\ref{sec:prelim}, we prove the anisotropic inequalities,
derive Duhamel's formula and estimate the entries of $K$.
Section~\ref{sec:proof} follows the four steps outlined above.
Subsections~\ref{sec:upper} and~\ref{sec:direction} establish the
upper bounds in Theorem~\ref{thm:main}. Subsections~\ref{sec:decay} and~\ref{sec:uniform}
establish the matching lower bounds~\eqref{eq:lower} and~\eqref{eq:uniform},
respectively.

\section{Preliminaries}\label{sec:prelim}
We use Euclidean norms for vectors, pairs and Hessians
$\nabla^2 f=(\p_i\p_j f)_{i,j=1,2}$ and denote the $L^2$ inner product
by $\langle\cdot,\cdot\rangle$. Throughout the paper, $C$ denotes a
positive constant that may vary from line to line and depends only on
$\nu$ and $\eta$, unless otherwise specified. In particular, $C$ is
independent of time and $\eps$.
\subsection{Anisotropic inequalities}\label{sec:anisotropic}
\begin{lemma}\label{lem:product}
If the right-hand sides are finite, we have
\begin{align}
 &\|fg\|_{L^2}
 \le C\big(\|f\|_{L^2}\,\|\p_2 f\|_{L^2}\,
           \|g\|_{L^2}\,\|\p_1 g\|_{L^2}\big)^{\frac{1}{2}},
       \label{eq:prod}\\
 &\|fg\|_{\mix}
 \le C\big(\|f\|_{L^2}+\|\p_2 f\|_{L^2}\big)\|g\|_{L^2},
       \label{eq:mixprod}\\
 &\sup_{\xi_1\in\R}\|\wh f(\xi_1,\cdot)\|_{L^2_{\xi_2}}
\le C\|f\|_{\mix},\label{eq:slice}\\
 &\sup_{x_1\in\R}\int_\R |\p_i g(x_1,x_2)|^2\dd x_2
 \le C\|\p_1g\|_{L^2}\,\|\p_i^2g\|_{L^2},
 \qquad g\in H^2,\quad i=1,2.\label{eq:derivslice}
\end{align}
In addition, if $f\in\mix$, then $\xi_1\mapsto\wh f(\xi_1,\cdot)$
is continuous from $\R$ to $L^2_{\xi_2}$.
\end{lemma}
\begin{proof}
By density of smooth functions, it suffices to consider $f,g\in C_c^\infty(\R^2)$.
We apply the fundamental theorem of calculus to $|f|^2$ in $x_2$
and to $|g|^2$ in $x_1$. The Cauchy--Schwarz inequality in $\R^2$ then gives
(see also~\cite[Lemma~3.2]{LaiWuXuZhangZhong2021})
\begin{align*}
 \|fg\|_{L^2}^2
 \le&\thickspace \left(\int_\R\sup_{x_2}|f|^2\dd x_1\right)
       \left(\int_\R\sup_{x_1}|g|^2\dd x_2\right)\\
 \le&\thickspace C\left(\int_{\R^2}|f|\,|\p_2 f|\dd x\right)
        \left(\int_{\R^2}|g|\,|\p_1 g|\dd x\right)\\
 \le&\thickspace C\|f\|_{L^2}\|\p_2 f\|_{L^2}\|g\|_{L^2}\|\p_1 g\|_{L^2}.
\end{align*}
For~\eqref{eq:mixprod}, we take the supremum of $|f|$ in $x_2$
and apply the Cauchy--Schwarz inequality in $x_1$ to obtain
\begin{align*}
 \|fg\|_{\mix}
 \le&\thickspace \left(\int_\R\sup_{x_2}|f|^2\dd x_1\right)^{\frac{1}{2}}\|g\|_{L^2}\\
 \le&\thickspace C\big(\|f\|_{L^2}\|\p_2f\|_{L^2}\big)^{\frac{1}{2}}\|g\|_{L^2}\\
 \le&\thickspace C\big(\|f\|_{L^2}+\|\p_2f\|_{L^2}\big)\|g\|_{L^2}.
\end{align*}
For~\eqref{eq:slice}, Plancherel's identity in $x_2$ and Minkowski's inequality give
\[
 \sup_{\xi_1\in\R}\|\wh f(\xi_1,\cdot)\|_{L^2_{\xi_2}}
 \le C\sup_{\xi_1\in\R}
 \left\|\int_\R e^{-ix_1\xi_1}f(x_1,\cdot)\dd x_1\right\|_{L^2_{x_2}}
 \le C\|f\|_{\mix}.
\]
The asserted continuity follows by dominated convergence in $x_1$.
To prove~\eqref{eq:derivslice} with $\p_1g$ on the right for both
values of $i$, we differentiate in $x_1$ and, when $i=2$, integrate
by parts in $x_2$. For real-valued $g$,
\begin{align*}
 \p_1\int_\R|\p_1g|^2\dd x_2=&\thickspace 2\int_\R\p_1g\,\p_1^2g\dd x_2,\\
 \p_1\int_\R|\p_2g|^2\dd x_2=&\thickspace -2\int_\R\p_1g\,\p_2^2g\dd x_2 .
\end{align*}
Integrating from $-\infty$ to $x_1$ and applying the Cauchy--Schwarz inequality
in the two spatial variables yields~\eqref{eq:derivslice}. For complex-valued
$g$, we add the identities for its real and imaginary parts before applying the inequality.
\end{proof}
\begin{lemma}[Vertical frequency cutoffs]\label{lem:vertical}
For $\rho>0$, let $\mathcal P_\rho$ be the vertical
low-frequency cutoff operator defined by
\[
 \widehat{\mathcal P_\rho f}(\xi)
 =
 \begin{cases}
 \widehat f(\xi), & |\xi_2|\le\rho,\\
 0, & |\xi_2|>\rho.
 \end{cases}
\]
For $j=0,1,2$, we have
\begin{align}
 &\|\p_2^j\mathcal P_\rho f\|_{L^2_{x_1}L^\infty_{x_2}}
\le C\rho^{j+\frac{1}{2}}\|f\|_{L^2}
 \label{eq:bern-low-L2}
 \end{align}
 and
 \begin{align}
 &\|\p_2^j\mathcal P_\rho f\|_{L^\infty}
\le C\rho^{j+\frac{1}{2}}
 \|f\|_{L^\infty_{x_1}L^2_{x_2}}.
 \label{eq:bern-low-Linf}
\end{align}
For $j=0,1$, we also have
\begin{equation}\label{eq:bern-high}
 \|\p_2^j\p_2^{-1}(\mathrm I-\mathcal P_\rho)f
 \|_{L^2_{x_1}L^\infty_{x_2}}
 \le C\rho^{j-\frac{3}{2}}\|\p_2 f\|_{L^2},
\end{equation}
where $\p_2^{-1}(\mathrm I-\mathcal P_\rho)$ has symbol
$(i\xi_2)^{-1}$ for $|\xi_2|>\rho$ and zero elsewhere.
The constant $C$ is independent of $\rho$.
\end{lemma}
\begin{proof}
For almost every $x_1$, Fourier inversion in $x_2$, the
Cauchy--Schwarz inequality and Plancherel's identity give
\[
 \|\p_2^j\mathcal P_\rho f(x_1,\cdot)\|_{L^\infty_{x_2}}
 \le C\left(\int_{|\xi_2|\le\rho}|\xi_2|^{2j}\dd\xi_2\right)^{\frac{1}{2}}
       \|f(x_1,\cdot)\|_{L^2_{x_2}}
 \le C\rho^{j+\frac{1}{2}}\|f(x_1,\cdot)\|_{L^2_{x_2}}.
\]
Taking the $L^2$ and $L^\infty$ norms in $x_1$ gives
\eqref{eq:bern-low-L2} and~\eqref{eq:bern-low-Linf}, respectively.
On $|\xi_2|>\rho$, we write $(i\xi_2)^{j-1}=(i\xi_2)^{j-2}i\xi_2$.
The same argument applied to $\p_2 f$ gives
\begin{align*}
 \|\p_2^j\p_2^{-1}(\mathrm I-\mathcal P_\rho)f\|_{L^2_{x_1}L^\infty_{x_2}}
 &\le C\left(\int_{|\xi_2|>\rho}|\xi_2|^{2j-4}\dd\xi_2\right)^{\frac{1}{2}}
       \|\p_2 f\|_{L^2}\\
 &\le C\rho^{j-\frac{3}{2}}\|\p_2 f\|_{L^2}.\qedhere
\end{align*}
\end{proof}

\subsection{Integral representation and kernel estimates}\label{sec:kernel}

We begin by justifying the description of the slow mode in
Subsection~\ref{sec:linear}. The characteristic equation
of $A(\xi)$ in~\eqref{eq:linear-fourier} is
\[
 (\lambda+\nu\xi_2^2)(\lambda+\eta\xi_1^2)
 =-\frac{\xi_1^2}{|\xi|^2}.
\]
For $1\le|\xi_2|\le2$, the roots at $\xi_1=0$ are uniformly
separated, so $\nu\xi_2^2+\lambda_1$ remains bounded away from zero
for $|\xi_1|$ sufficiently small.
Consequently, $|\lambda_1|\le C\xi_1^2$. Substitution into the characteristic equation gives, uniformly on the same band,
\begin{equation}\label{eq:slow-expansion}
 \lambda_1
 =-\left(\eta+\frac{1}{|\xi|^2(\nu\xi_2^2+\lambda_1)}\right)\xi_1^2
,\qquad
 \left|\lambda_1+\left(\eta+\frac{1}{\nu\xi_2^4}\right)\xi_1^2\right|
 \le C\xi_1^4.
\end{equation}
In particular, $-\lambda_1\approx\xi_1^2$, and the first row
of~\eqref{eq:linear-fourier} on the corresponding eigenspace gives
$|\xi_2v^\Lin|\approx|\xi_1|\,|\wh{\theta^\Lin}|$.

To estimate the nonlinear terms, we need a representation
of $K(t,\xi)$ valid for all $\xi\ne0$, including frequencies
at which the two eigenvalues coincide.
For this purpose, we recall the following identity.

\smallskip
\noindent\textit{The Cayley--Hamilton identity.}
Let $B$ be a $2\times2$ matrix with eigenvalues
$\lambda_1$ and $\lambda_2$, counted with algebraic
multiplicity. Then
\begin{equation}\label{eq:CH}
 (B-\lambda_1 I)(B-\lambda_2 I)
 =B^2-\operatorname{tr}(B)B+\det(B)I=0.
\end{equation}

Applying~\eqref{eq:CH} to $A(\xi)$ gives
\[
 (A(\xi)-\lambda_2 I)^2
 =(\lambda_1-\lambda_2)(A(\xi)-\lambda_2 I).
\]
Expanding $e^{t(A(\xi)-\lambda_2 I)}$ in a power series,
we obtain from~\eqref{eq:linear-kernel}
\[
 K(t,\xi)=e^{t\lambda_2}I+
 \frac{e^{t\lambda_1}-e^{t\lambda_2}}
 {\lambda_1-\lambda_2}\big(A(\xi)-\lambda_2 I\big).
\]
When $\lambda_1=\lambda_2$, the quotient is understood
as $te^{t\lambda_1}$.
In particular, $K_2=-K_3$.
In what follows, we often suppress the dependence on $\xi$.

For the nonlinear solution of~\eqref{eq:system}, we apply the
same projection as in~\eqref{eq:linear-fourier} and write
\[
 \wh u=\frac{(-\xi_2,\xi_1)}{|\xi|}\,v,\qquad
 v=\frac{-\xi_2\wh u_1+\xi_1\wh u_2}{|\xi|},\qquad
 |v|=|\wh u|.
\]
Note that $v(0,\xi)=v^\Lin(0,\xi)$ since the initial data
coincide.
Using incompressibility to write the transport terms as
$\diver(u\otimes u)$ and $\diver(u\theta)$, we take the Fourier
transform of~\eqref{eq:system} and project the velocity equation
onto $\frac{(-\xi_2,\xi_1)}{|\xi|}$ to obtain
\begin{equation}\label{eq:fourier}
 \p_t\binom{v}{\wh\theta}
=A(\xi)
 \binom{v}{\wh\theta}+\binom{N_1}{N_2},
 \quad
 \begin{cases}
 N_1=-\frac{(-\xi_2,\xi_1)}{|\xi|}\cdot\wh{\diver(u\otimes u)},\\[3pt]
 N_2=-i\xi\cdot\wh{u\theta}.
 \end{cases}
\end{equation}
By~\eqref{eq:stability} and $H^2(\R^2)\hookrightarrow L^\infty(\R^2)$,
the right-hand side of~\eqref{eq:fourier} belongs to
$L^\infty_{\rm loc}([0,\infty),L^2_\xi)$. Thus, for almost every
$\xi\ne0$, both $v(\cdot,\xi)$ and $\wh\theta(\cdot,\xi)$ have locally
absolutely continuous representatives. For $0\le s\le t$, Duhamel's
formula with $K$ as in~\eqref{eq:linear-kernel} gives
\begin{align}
 v(t)&=K_1(t-s)v(s)+K_2(t-s)\wh\theta(s)
 +\int_s^t\big(K_1(t-\tau)N_1(\tau)+K_2(t-\tau)N_2(\tau)\big)\dd\tau,
 \label{eq:mild-v}\\*
 \wh\theta(t)&=K_3(t-s)v(s)+K_4(t-s)\wh\theta(s)
 +\int_s^t\big(K_3(t-\tau)N_1(\tau)+K_4(t-\tau)N_2(\tau)\big)\dd\tau.
 \label{eq:mild-theta}
\end{align}
We first estimate the off-diagonal entries of $K$. These estimates
also quantify the error in approximating the diagonal entries by the
one-dimensional heat kernels. We use the Euclidean operator norm.
\begin{lemma}[Kernel estimates]\label{lem:kernel}
For any $t>0$ and $\xi\ne0$,
\begin{align}
 &\|K(t)\|\le 1,\label{eq:contract}\\
 &K_2(t)=-K_3(t),\label{eq:skew}\\
 &|\xi|\,|K_3(t)|\le C(1+t)^{-\frac{1}{2}},\label{eq:cross}\\
 &(1+\xi_2^2)|\xi|\,|K_3(t)|\le C\big((1+t)^{-\frac{1}{2}}+|\xi_1|\big).
 \label{eq:weighted-cross}\\
\intertext{If $\xi_2\ne0$, then}
 &|K_2(t)|\le \frac{|\xi_1|}{\nu|\xi|\xi_2^2},\label{eq:k2vert}\\
 &|K_4(t)-e^{-\eta\xi_1^2t}|\le \frac{t\xi_1^2}{\nu|\xi|^2\xi_2^2},\label{eq:k4heat}\\
 \intertext{If $\xi_1\ne0$, then}
 &|K_3(t)|\le \frac{1}{\eta|\xi|\,|\xi_1|},\label{eq:k3horiz}\\
 &|K_1(t)-e^{-\nu\xi_2^2t}|\le \frac{t}{\eta|\xi|^2}.\label{eq:k1heat}
\end{align}
\end{lemma}
\begin{proof}
Fix $\xi\ne0$. Taking the real part of the $\mathbb C^2$
inner product of the linearized Fourier system with
$(v^\Lin,\wh{\theta^\Lin})$ yields
\[
 \frac{1}{2}\frac{\mathrm d}{\mathrm dt}
 \big(|v^\Lin|^2+|\wh{\theta^\Lin}|^2\big)
 +\nu\xi_2^2|v^\Lin|^2+\eta\xi_1^2|\wh{\theta^\Lin}|^2=0.
\]
Since the initial data are arbitrary, this directly implies
$\|K(t)\|\le1$.
Applying the energy identity to each column of $K$ and using
the relation $K_2=-K_3$, we obtain
\[
  (\nu \xi_2^2+\eta \xi_1^2)\int_0^t|K_3(\tau)|^2\dd\tau\le C.
\]
To establish the pointwise bound, we use the semigroup
property $K(t)=K(t-\tau)K(\tau)$, whose $(2,1)$ entry reads
\[
 K_3(t)=K_3(t-\tau)K_1(\tau)+K_4(t-\tau)K_3(\tau).
\]
Since $|K_1|,|K_4|\le1$, squaring both sides and integrating
over $\tau\in[0,t]$ yields
\[
 t|K_3(t)|^2\le C\int_0^t|K_3(\tau)|^2\dd\tau
 \le\frac{C}{\nu \xi_2^2+\eta \xi_1^2}\le\frac{C}{|\xi|^2}.
\]
Integrating the equations for the entries of $K$ in $\p_tK=AK$
with $K(0)=I$, we obtain
\begin{align*}
 K_1(t)=&\thickspace e^{-\nu\xi_2^2t}
 +\frac{\xi_1}{|\xi|}\int_0^t e^{-\nu\xi_2^2(t-s)}K_3(s)\dd s,\\
 K_2(t)=&\thickspace \frac{\xi_1}{|\xi|}\int_0^t e^{-\nu\xi_2^2(t-s)}K_4(s)\dd s,\\
 K_3(t)=&\thickspace -\frac{\xi_1}{|\xi|}\int_0^t e^{-\eta\xi_1^2(t-s)}K_1(s)\dd s,\\
 K_4(t)=&\thickspace e^{-\eta\xi_1^2t}
 -\frac{\xi_1}{|\xi|}\int_0^t e^{-\eta\xi_1^2(t-s)}K_2(s)\dd s.
\end{align*}
For $0<t\le1$, the third identity and the Cauchy--Schwarz inequality give
$|\xi|\,|K_3(t)|\le |\xi_1|\int_0^t e^{-\eta\xi_1^2(t-s)}\dd s
\le (\frac{t}{2\eta})^{\frac12}$.
Together with the semigroup estimate above, this proves~\eqref{eq:cross}.
Using $|K_4|\le1$ in the second identity and $|K_1|\le1$ in the
third gives~\eqref{eq:k2vert} and~\eqref{eq:k3horiz}, respectively.
Substituting the bound for $K_3$ into the first identity gives
\eqref{eq:k1heat}, and substituting the bound for $K_2$ into the
last gives~\eqref{eq:k4heat}.
By~\eqref{eq:skew} and~\eqref{eq:k2vert},
$\xi_2^2|\xi|\,|K_3|\le C|\xi_1|$, also when $\xi_2=0$.
Adding~\eqref{eq:cross} proves~\eqref{eq:weighted-cross}.
\end{proof}
Applying $\|\wh f\|_{L^\infty}\le\|f\|_{L^1}$ to the products in
\eqref{eq:fourier} and the Cauchy--Schwarz inequality, we obtain
\begin{equation}\label{eq:source-pointwise}
\begin{aligned}[t]
 |N_1(t,\xi)|+|N_2(t,\xi)|
 &\le C|\xi|\big(\|u\otimes u\|_{L^1}+\|u\theta\|_{L^1}\big)\\
 &\le C|\xi|\big(\|u\|_{L^2}^2+\|u\|_{L^2}\|\theta\|_{L^2}\big)
 \le C|\xi|\,\|(u,\theta)(t)\|_{L^2}^2.
\end{aligned}
\end{equation}
It follows from~\eqref{eq:contract} that
\begin{equation}\label{eq:rough}
\left|\int_0^t K(t-\tau)
\binom{N_1(\tau)}{N_2(\tau)}\dd\tau\right|
\le C|\xi|\int_0^t
\|(u,\theta)(\tau)\|_{L^2}^2\dd\tau.
\end{equation}

The following lemma will be used to estimate $\p_2u$
and $\p_1\theta$. Since $(t-\tau)^{-\frac{1}{2}}$ is
not square integrable near $\tau=t$, we exploit the
energy identity to bound the kernels in $L^2$ in time
before taking the supremum over $\xi$.
\begin{lemma}[Derivative estimates for the kernels]\label{lem:diff-kernel}
For $\tau>0$ and $\xi\ne0$, we have
\begin{align}
 \nu\xi_2^2\big(|K_1|^2+|K_2|^2\big)
 +\eta\xi_1^2\big(|K_3|^2+|K_4|^2\big)
 \le&\thickspace \frac{C}{\tau},\label{eq:first-rows}\\
 \xi_2^2|K_1|+|\xi_1\xi_2|\,|K_2|+\xi_1^2|K_4|
 \le&\thickspace \frac{C}{\tau},\label{eq:second-rows}
\end{align}
where the kernels are evaluated at $(\tau,\xi)$.
Let $t>0$ and $F\in L^2([\frac{t}{2},t]\times\R^2_\xi)$.
For $j=1,2$, we have
\begin{equation}\label{eq:tt}
\begin{aligned}[t]
 &\left\|\int_{\frac{t}{2}}^t\xi_2 K_j(t-\tau)F(\tau)\dd\tau\right\|_{L^2_\xi}
 +\left\|\int_{\frac{t}{2}}^t\xi_1 K_{j+2}(t-\tau)F(\tau)\dd\tau\right\|_{L^2_\xi}\le C\left(\int_{\frac{t}{2}}^t\|F(\tau)\|_{L^2_\xi}^2\dd\tau\right)^{\frac{1}{2}} .
\end{aligned}
\end{equation}
\end{lemma}
\begin{proof}
Applying the energy identity in the proof of Lemma~\ref{lem:kernel} to each column of $K$, we obtain
\[
 \int_0^\infty\big(\nu\xi_2^2|K_j(s)|^2
             +\eta\xi_1^2|K_{j+2}(s)|^2\big)\dd s
 \le C,\qquad j=1,2.
\]
For $0<s<\tau$, the identity $K(\tau)=K(s)K(\tau-s)$ and
\eqref{eq:contract} show that the Euclidean norm of each row of
$K(\tau)$ is at most that of the same row of $K(s)$.
Thus, the left-hand side of~\eqref{eq:first-rows} is nonincreasing
in $\tau$. Integrating over $(0,\tau)$ and using the column bounds proves~\eqref{eq:first-rows}.

By~\eqref{eq:skew}, each column has the same norm as the
corresponding row. Applying the Cauchy--Schwarz inequality to
the entries of $K(\tau)=K\left(\frac{\tau}{2}\right)^2$ and
\eqref{eq:first-rows} at $\frac{\tau}{2}$, we obtain
\begin{align*}
 \xi_2^2|K_1(\tau)|
 \le&\thickspace \xi_2^2\big(|K_1|^2+|K_2|^2\big)\le\frac{C}{\tau},\\
 |\xi_1\xi_2 K_2(\tau)|
 \le&\thickspace |\xi_1\xi_2|\big(|K_1|^2+|K_2|^2\big)^{\frac{1}{2}}
                  \big(|K_3|^2+|K_4|^2\big)^{\frac{1}{2}}
 \le\frac{C}{\tau},\\
 \xi_1^2|K_4(\tau)|
 \le&\thickspace \xi_1^2\big(|K_3|^2+|K_4|^2\big)\le\frac{C}{\tau},
\end{align*}
where the kernels on the right are evaluated at $\frac{\tau}{2}$.
This proves~\eqref{eq:second-rows}.

For almost every $\xi$, Cauchy--Schwarz in time and the bound
for the $j$th column give
\begin{align*}
 &\left|\int_{\frac{t}{2}}^t\xi_2 K_j(t-\tau)F(\tau,\xi)\dd\tau\right|^2
 +\left|\int_{\frac{t}{2}}^t\xi_1 K_{j+2}(t-\tau)F(\tau,\xi)\dd\tau\right|^2\\
 \le&\int_0^{\frac{t}{2}}\big(\xi_2^2|K_j(s)|^2+
          \xi_1^2|K_{j+2}(s)|^2\big)\dd s
           \int_{\frac{t}{2}}^t|F(\tau,\xi)|^2\dd\tau
 \le C\int_{\frac{t}{2}}^t|F(\tau,\xi)|^2\dd\tau .
\end{align*}
Integrating with respect to $\xi$ and taking square roots
yields~\eqref{eq:tt}.
\end{proof}
We now turn to the estimates for~\eqref{eq:l2upper}.
On the strip $\Omega$, we need to bound the $L^2$ norm
of $|\xi|K_j$ for $j=1,2,3$.
By~\eqref{eq:k4heat}, $K_4$ has a nonzero limit as
$|\xi_2|\to\infty$ for each fixed $\xi_1$.
To estimate $K_4$ and $\xi_1K_4$, we take the supremum
over $\xi_2$ before integrating with respect to $\xi_1$.

\begin{lemma}[Kernel bounds for the decay of the solution]\label{lem:direct}
There exist constants $c,C>0$, depending only on $\nu$ and $\eta$,
such that, for $s>0$ and $\xi\ne0$,
\begin{equation}\label{eq:spectrum}
 \|K(s,\xi)\|\le C\exp\left(-cs\frac{\xi_1^2}{(1+\xi_1^2)^2}\right).
\end{equation}
On the strip $\Omega$, we have
\begin{align}
 \sum_{j=1}^3\big\||\xi|K_j(s)\big\|_{L^2(\Omega)}
 \le&\thickspace Cs^{-\frac{3}{4}},\label{eq:three}\\
 \big\||\xi_1|^kK_j(s)\big\|_{L^2_{\xi_1}(|\xi_1|\le1)L^\infty_{\xi_2}}
 \le&\thickspace C(1+s)^{-\frac{1}{4}-\frac{k}{2}},\qquad j=3,4,\quad k=0,1.
 \label{eq:fourth}
\end{align}
\end{lemma}
\begin{proof}
If the eigenvalues of $A(\xi)$ are nonreal, then
$-\operatorname{Re}\lambda_j=\frac{\nu\xi_2^2+\eta\xi_1^2}{2}\ge c\xi_1^2$.
If the eigenvalues are real, both are nonpositive. Hence, for $j=1,2$,
\[
 -\lambda_j\ge\frac{\lambda_1\lambda_2}{-(\lambda_1+\lambda_2)}
 =\frac{\nu\eta\xi_1^2\xi_2^2+\frac{\xi_1^2}{|\xi|^2}}
        {\nu\xi_2^2+\eta\xi_1^2}.
\]
When $|\xi_2|<|\xi_1|$, we have $|\xi|^2\le 2\xi_1^2$. Keeping
the second term in the numerator gives
\[
 -\lambda_j\ge
 \frac{\xi_1^2}{|\xi|^2(\nu\xi_2^2+\eta\xi_1^2)}
 \ge\frac{1}{2(\nu+\eta)\xi_1^2}.
\]
When $|\xi_2|\ge|\xi_1|$, we keep the first term and obtain
\[
 -\lambda_j\ge
 \frac{\nu\eta\xi_1^2\xi_2^2}{\nu\xi_2^2+\eta\xi_1^2}
 \ge\frac{\nu\eta}{\nu+\eta}\xi_1^2.
\]
Since $\frac{\xi_1^2}{(1+\xi_1^2)^2}\le\xi_1^2$ and
$\frac{\xi_1^2}{(1+\xi_1^2)^2}\le|\xi_1|^{-2}$ for $\xi_1\ne0$,
we obtain in all cases
\[
 -\operatorname{Re}\lambda_j\ge c\frac{\xi_1^2}{(1+\xi_1^2)^2},
 \qquad j=1,2.
\]
To obtain a uniform bound even when the eigenvalues
coincide, we apply the Cayley--Hamilton
identity~\eqref{eq:CH} to $K(\frac{s}{2})$,
whose eigenvalues are $e^{\frac{s\lambda_j}{2}}$,
$j=1,2$.
Since $K(s)=K(\frac{s}{2})^2$ and
$\|K(\frac{s}{2})\|\le1$ by~\eqref{eq:contract},
we have
\begin{align*}
 \|K(s)\|
 &=\left\|\operatorname{tr}\big(K(\frac{s}{2})\big)K(\frac{s}{2})
          -\det\big(K(\frac{s}{2})\big)I\right\|\\
 &\le e^{\frac{s\operatorname{Re}\lambda_1}{2}}
      +e^{\frac{s\operatorname{Re}\lambda_2}{2}}
      +e^{\frac{s\operatorname{Re}(\lambda_1+\lambda_2)}{2}}
 \le 3\max_{j=1,2}e^{\frac{s\operatorname{Re}\lambda_j}{2}}.
\end{align*}
This establishes~\eqref{eq:spectrum}.

On $\Omega$, \eqref{eq:spectrum} yields
$\|K(s)\|\le Ce^{-cs\xi_1^2}$ upon possibly reducing $c$.
Integrating $|\xi_1|^{2k}e^{-2cs\xi_1^2}$ over $|\xi_1|\le1$
yields~\eqref{eq:fourth}.
Since $K(0,\xi)=\mathrm I$, this bound also holds at $s=0$.
For~\eqref{eq:three}, we also need
integrability in $\xi_2$. We use
$K_3(s)=K_3(\frac{s}{2})(K_1(\frac{s}{2})+K_4(\frac{s}{2}))$ and apply
\eqref{eq:weighted-cross} to $K_3$ and~\eqref{eq:spectrum} to the diagonal
entries. Recalling that $K_2=-K_3$, we obtain
\[
 |\xi|\,|K_2(s)|=|\xi|\,|K_3(s)|
 \le \frac{C}{1+\xi_2^2}
   \big((1+s)^{-\frac{1}{2}}+|\xi_1|\big)e^{-cs\xi_1^2}.
\]
The $L^2$ norm of the right-hand side on $\Omega$ is bounded
by $C(1+s)^{-\frac{3}{4}}$. To estimate $K_1$, we write
$K_1(s)=K_1(\frac{s}{2})^2+K_2(\frac{s}{2})K_3(\frac{s}{2})$.
Applying~\eqref{eq:first-rows} to the first row and
\eqref{eq:spectrum} to the first column, we obtain
\[
 |\xi|\,|K_1(s)|\le C(s^{-\frac{1}{2}}+|\xi_1|)e^{-cs\xi_1^2}
 \qquad (\xi\in\Omega,\ |\xi_2|\le1).
\]
For $|\xi_2|>1$, it follows from~\eqref{eq:second-rows} that
$\xi_2^2|K_1(s)|\le Cs^{-1}$. Combining this estimate
with~\eqref{eq:contract} yields
\[
 |K_1(s)|
 \le C\min\left\{1,\frac{1}{s\xi_2^2}\right\}
 \le \frac{C}{1+s\xi_2^2}.
\]
Since $|\xi|^2\le 2\xi_2^2$ for $\xi\in\Omega$ with $|\xi_2|>1$, we have
\[
 \int_{\xi\in\Omega,\ |\xi_2|>1}
 |\xi|^2|K_1(s)|^2\dd\xi
 \le C\int_\R\frac{\xi_2^2}{(1+s\xi_2^2)^2}\dd\xi_2
 \le Cs^{-\frac{3}{2}}.
\]
This completes the proof of~\eqref{eq:three}.
\end{proof}
\section{Proof of Theorem~\ref{thm:main}}\label{sec:proof}

Let $(u_0,\theta_0)$ satisfy~\eqref{eq:small} with
$\nabla\cdot u_0=0$, and let $(u,\theta)$ be the corresponding
global solution given by~\cite[Theorem~1.4]{BenSaidPandeyWu2022}.
By~\eqref{eq:stability}, $(u,\theta)\in L^\infty(0,\infty;H^2)$.
Applying the Leray projection to the velocity equation and using
the Sobolev embedding $H^2(\R^2)\hookrightarrow L^\infty(\R^2)$,
we deduce from~\eqref{eq:system} that
$\p_t(u,\theta)\in L^\infty_{\rm loc}([0,\infty);L^2)$.
Sobolev interpolation with the uniform $H^2$ bound then yields
$(u,\theta)\in C([0,\infty);H^1)$.

We first establish~\eqref{eq:l2upper} without assuming any
a priori decay of the derivatives. We then use this estimate
to derive~\eqref{eq:sharpderivatives} and~\eqref{eq:upper}.
The nondegeneracy condition~\eqref{eq:trace} is used only
in the proof of the lower bounds in Subsection~\ref{sec:decay}.

\subsection{\texorpdfstring{$L^2$}{L2} decay of the solution}
\label{sec:upper}

If $\eps=0$, then $(u,\theta)\equiv0$ by~\eqref{eq:stability}.
We may therefore assume that $\eps>0$.
Let $C_0\ge1$ be a constant to be chosen below and take
$\eps_0$ sufficiently small so that $C_0\eps_0\le1$.
Throughout this subsection, $C$ is independent of $C_0$.
For fixed $T>0$, we make the bootstrap assumption
\[
 \|(u,\theta)(t)\|_{L^2}
 \le C_0\eps(1+t)^{-\frac{1}{4}},
 \qquad 0\le t\le T.
\]
We shall show that, by choosing $C_0$ sufficiently large
and then $\eps_0$ sufficiently small (both independently of $T$),
this bound can be improved to
\[
 \|(u,\theta)(t)\|_{L^2}
 \le \frac{C_0\eps}{2}(1+t)^{-\frac{1}{4}},
 \qquad 0\le t\le T.
\]
A continuity argument then yields~\eqref{eq:l2upper}
for all $t\ge0$.

We now establish the improved bound.
Taking the $L^2$ inner product of~\eqref{eq:system}
with $(u,\theta)$ and using $\nabla\cdot u=0$, we obtain
\begin{equation}\label{eq:basic-proof}
 \frac{1}{2}\frac{d}{dt}\|(u,\theta)(t)\|_{L^2}^2
 +\nu\|\p_2u(t)\|_{L^2}^2
 +\eta\|\p_1\theta(t)\|_{L^2}^2=0.
\end{equation}
In particular, $\|(u,\theta)(t)\|_{L^2}\le\eps$,
which gives the desired bound for
$0\le t\le\min\{1,T\}$ provided that $C_0$ is
sufficiently large.

Fix $1\le t\le T$. Integrating~\eqref{eq:basic-proof}
over $\left[\frac{t}{2},t\right]$ and using the bootstrap
assumption at time $\frac{t}{2}$, we obtain
\begin{equation}\label{eq:window}
 \left(\int_{\frac{t}{2}}^t
 \bigl(\|\p_2u\|_{L^2}^2+\|\p_1\theta\|_{L^2}^2\bigr)
 \dd\tau\right)^{\frac{1}{2}}
 \le C\left\|(u,\theta)\left(\frac{t}{2}\right)\right\|_{L^2}
 \le CC_0\eps(1+t)^{-\frac{1}{4}}.
\end{equation}
By Plancherel's identity and $|\wh u|=|v|$, we have
\[
 2\pi\|(u,\theta)(t)\|_{L^2}
 \le \|(v,\wh\theta)(t)\|_{\OmegaMark{L^2(\Omega)}}
 +\|(v,\wh\theta)(t)\|_{L^2(\Omega^c)}.
\]

\subsubsection{Estimates at low horizontal frequencies}\label{sec:low-temperature}
To estimate $\|(v,\wh\theta)(t)\|_{\OmegaMark{L^2(\Omega)}}$, we set $s=0$
in~\eqref{eq:mild-v}--\eqref{eq:mild-theta} and write
\begin{align}
 v(t)=&\thickspace \underbrace{K_1(t)v(0)+K_2(t)\wh\theta_0}_{I_1}
 +\underbrace{\int_0^t K_1(t-\tau)N_1(\tau)\dd\tau}_{I_2}
 +\underbrace{\int_0^t K_2(t-\tau)N_2(\tau)\dd\tau}_{I_3},
 \label{eq:sixu}\\
 \wh\theta(t)=&\thickspace \underbrace{K_3(t)v(0)+K_4(t)\wh\theta_0}_{J_1}
 +\underbrace{\int_0^t K_3(t-\tau)N_1(\tau)\dd\tau}_{J_2}
 +\underbrace{\int_0^t K_4(t-\tau)N_2(\tau)\dd\tau}_{J_3}.
 \label{eq:sixt}
\end{align}
By~\eqref{eq:linear-kernel}, $I_1=v^\Lin(t)$ and
$J_1=\wh{\theta^\Lin}(t)$.
On $\OmegaMark{\Omega}$, \eqref{eq:spectrum} gives
$|K_j(t,\xi)|\le Ce^{-ct\xi_1^2}$ for $j=1,2,3,4$.
Writing $K_j=K_j(t,\xi)$ and using $|v(0)|=|\wh u_0|$
and~\eqref{eq:slice}, we obtain
\begin{equation}\label{eq:databounds}
\begin{aligned}[t]
 &\thickspace \|I_1\|_{\OmegaMark{L^2(\Omega)}}+\|J_1\|_{\OmegaMark{L^2(\Omega)}}\\
 \le&\thickspace \|K_1v(0)\|_{\OmegaMark{L^2(\Omega)}}
           +\|K_2\wh\theta_0\|_{\OmegaMark{L^2(\Omega)}}
   +\|K_3v(0)\|_{\OmegaMark{L^2(\Omega)}}
              +\|K_4\wh\theta_0\|_{\OmegaMark{L^2(\Omega)}}\\
 \le&\thickspace C\left(\int_{\OmegaMark{|\xi_1|\le1}}e^{-2ct\xi_1^2}\dd\xi_1\right)^{\frac{1}{2}}
 \left(\sup_{\Revision{|\xi_1|\le1}}\|\wh u_0(\xi_1,\cdot)\|_{L^2_{\xi_2}}
      +\sup_{\Revision{|\xi_1|\le1}}\|\wh\theta_0(\xi_1,\cdot)\|_{L^2_{\xi_2}}\right)\\
 \le&\thickspace C(1+t)^{-\frac{1}{4}}
 \big(\|u_0\|_{\mix}+\|\theta_0\|_{\mix}\big)
 \le C\eps (1+t)^{-\frac{1}{4}}.
\end{aligned}
\end{equation}
By~\eqref{eq:source-pointwise} and the bootstrap assumption,
\begin{align}\label{eq:Ndirect}
 |N_1(\tau,\xi)|+|N_2(\tau,\xi)|
 \le CC_0^2\eps^2|\xi|(1+\tau)^{-\frac{1}{2}},
 \qquad 0\le\tau\le t.
\end{align}
\Revision{The kernels in $I_2$, $I_3$ and $J_2$ are $K_1$, $K_2$ and $K_3$, respectively.}
\Revision{Minkowski's inequality,} \eqref{eq:Ndirect}
and~\eqref{eq:three} \Revision{give}
\begin{align}
 &\|I_2\|_{\OmegaMark{L^2(\Omega)}}+\|I_3\|_{\OmegaMark{L^2(\Omega)}}
     +\|J_2\|_{\OmegaMark{L^2(\Omega)}}\label{eq:threeint}\\*
 \le&\thickspace CC_0^2\eps^2\int_0^t (1+\tau)^{-\frac{1}{2}}
       \sum_{j=1}^3\big\||\xi|K_j(t-\tau)\big\|_{\OmegaMark{L^2(\Omega)}}\dd\tau\notag\\
 \le&\thickspace CC_0^2\eps^2\int_0^t(t-\tau)^{-\frac{3}{4}}(1+\tau)^{-\frac{1}{2}}\dd\tau\notag\\
 \le&\thickspace CC_0^2\eps^2 (1+t)^{-\frac{1}{4}}
         \int_0^1(1-s)^{-\frac{3}{4}}s^{-\frac{1}{2}}\dd s\notag\\*
 \le&\thickspace CC_0^2\eps^2 (1+t)^{-\frac{1}{4}},\notag
\end{align}
\revise{where we used the change of variables $\tau=ts$} and $1+t\le 2t$.
To estimate $J_3$, we substitute the expression for $N_2$
from~\eqref{eq:fourier} into~\eqref{eq:sixt} and write
\begin{align*}
 J_3
 =&\thickspace \int_0^t K_4(t-\tau)N_2(\tau)\dd\tau\\
 =&\thickspace -i\int_0^t K_4(t-\tau)
 \big(\xi_1\wh{u_1\theta}(\tau)+\xi_2\wh{u_2\theta}(\tau)\big)\dd\tau\\
 =&\thickspace \underbrace{-i\xi_1\int_0^t K_4(t-\tau)\wh{u_1\theta}(\tau)\dd\tau}_{J_{3,1}}
   +\underbrace{\left(-i\xi_2\int_0^t K_4(t-\tau)\wh{u_2\theta}(\tau)\dd\tau\right)}_{J_{3,2}}.
\end{align*}
For $J_{3,1}$, we use Minkowski's inequality,
\eqref{eq:fourth} with $k=1$, \eqref{eq:slice} and~\eqref{eq:mixprod}.
\Revision{We estimate the time convolution as in~\eqref{eq:threeint} and control the term
involving $\p_2u$ by~\eqref{eq:basic-proof} on $[0,\frac{t}{2}]$
and~\eqref{eq:window} on $[\frac{t}{2},t]$.} Thus,
\begin{align*}
 \|J_{3,1}\|_{\OmegaMark{L^2(\Omega)}}
 \le&\thickspace \int_0^t\|\xi_1K_4(t-\tau)\|_{\Revision{\OmegaMark{L^2_{\xi_1}L^\infty_{\xi_2}(\Omega)}}}
       \sup_{\Revision{|\xi_1|\le1}}\|\wh{u_1\theta}(\tau)\|_{L^2_{\xi_2}}\dd\tau\\
 \le&\thickspace C\int_0^t(1+t-\tau)^{-\frac{3}{4}}
       \|(u_1\theta)(\tau)\|_{\mix}\dd\tau\\
 \le&\thickspace C\int_0^t(1+t-\tau)^{-\frac{3}{4}}
       \big(\|u_1(\tau)\|_{L^2}+\|\p_2u_1(\tau)\|_{L^2}\big)
       \|\theta(\tau)\|_{L^2}\dd\tau\\
 \le&\thickspace C\int_0^t(1+t-\tau)^{-\frac{3}{4}}
       \big(C_0^2\eps^2(1+\tau)^{-\frac{1}{2}}+\|\p_2u(\tau)\|_{L^2}^2\big)\dd\tau\\
 \le&\thickspace C C_0^2\eps^2 (1+t)^{-\frac{1}{4}}
       +C(1+t)^{-\frac{3}{4}}\int_0^{\frac{t}{2}}\|\p_2u(\tau)\|_{L^2}^2\dd\tau
       +C\int_{\frac{t}{2}}^t\|\p_2u(\tau)\|_{L^2}^2\dd\tau\\
 \le&\thickspace C C_0^2\eps^2 (1+t)^{-\frac{1}{4}}+C\eps^2 (1+t)^{-\frac{3}{4}}
       +C C_0^2\eps^2(1+t)^{-\frac{1}{2}}\\
 \le&\thickspace C C_0^2\eps^2(1+t)^{-\frac{1}{4}} .
\end{align*}

\smallskip
\noindent\textit{Estimate of the vertical transport term.}
It remains to estimate $J_{3,2}$ on $\OmegaMark{\Omega}$.
We shall show that, for $1\le t\le T$,
\begin{equation}\label{eq:flux-goal}
 \|J_{3,2}\|_{\OmegaMark{L^2(\Omega)}}
 \le C C_0^2\eps^2(1+t)^{-\frac{1}{4}}.
\end{equation}
\Revision{The estimate~\eqref{eq:fourth} used for $J_{3,1}$ fails with $\xi_2K_4$
in place of $\xi_1K_4$. Indeed, by}~\eqref{eq:k4heat}, for each fixed $s>0$ and $\OmegaMark{|\xi_1|\le1}$,
\[
 \lim_{|\xi_2|\to\infty}K_4(s,\xi)=e^{-\eta\xi_1^2s}>0,
 \qquad \sup_{\xi_2\Revision{\in\R}}|\xi_2 K_4(s,\xi)|=\infty .
\]
Thus $K_4$ provides no vertical smoothing\Revision{.}
Writing $i\xi_2\wh{u_2\theta}=\wh{\p_2(u_2\theta)}$, we apply
Minkowski's inequality, \eqref{eq:slice} and~\eqref{eq:fourth} with $k=0$.
The product rule, \eqref{eq:mixprod}, \eqref{eq:stability} and the
bootstrap assumption give \Revision{only}
\[
\begin{aligned}
 \|J_{3,2}\|_{\OmegaMark{L^2(\Omega)}}
 &\le C\int_0^t (1+t-\tau)^{-\frac{1}{4}}
       \|\p_2(u_2\theta)(\tau)\|_{\mix}\dd\tau\\
 &\le C C_0\eps^2\int_0^t
       (1+t-\tau)^{-\frac{1}{4}}(1+\tau)^{-\frac{1}{4}}\dd\tau\\
 &\le C C_0\eps^2 (1+t)^{\frac{1}{2}}.
\end{aligned}
\]
This bound is insufficient to close the bootstrap argument.
\Revision{The difficulty lies in $u_2\p_2\theta$. The energy identity~\eqref{eq:basic-proof}
controls $\p_2u_2$ in space-time $L^2$ but gives no such bound for $\p_2\theta$.}

To obtain~\eqref{eq:flux-goal}, we decompose $u_2$ and $\theta$ into
low and high vertical frequencies.
We use the temperature equation for the products with at least
one low-frequency factor and incompressibility for the high-high interaction.

We shall choose the vertical cutoff separately on each dyadic time interval.
For now, let $0\le\alpha<\beta\le t$ and fix $0<\rho\le1$ on $[\alpha,\beta]$.
\revise{With $\mathcal P_\rho$ as in Lemma~\ref{lem:vertical}, we decompose
\begin{equation}\label{eq:vertical-products}
\begin{aligned}
 u_2\theta
 ={}&u_2\mathcal P_\rho\theta
    +(\mathcal P_\rho u_2)(\mathrm I-\mathcal P_\rho)\theta+[(\mathrm I-\mathcal P_\rho)u_2][(\mathrm I-\mathcal P_\rho)\theta].
\end{aligned}
\end{equation}}
Since $\rho$ is independent of time on $[\alpha,\beta]$,
$\mathcal P_\rho$ commutes with both $\p_t$ and $\p_1^2$.
Applying $\mathcal P_\rho$ to the temperature equation in~\eqref{eq:system} gives
\[
 \p_t\mathcal P_\rho\theta
 +\mathcal P_\rho(u\cdot\nabla\theta)
 +\mathcal P_\rho u_2
 =\eta\p_1^2\mathcal P_\rho\theta.
\]
\revise{To recover the first two terms in~\eqref{eq:vertical-products},}
we multiply the original temperature equation
by $\mathcal P_\rho\theta$ and the projected equation by
$(\mathrm I-\mathcal P_\rho)\theta$. This yields
\begin{equation}\label{eq:temperature-times-low}
 (\mathcal P_\rho\theta)\p_t\theta
  +(\mathcal P_\rho\theta)(u\cdot\nabla\theta)
  +u_2\mathcal P_\rho\theta
  =\eta(\mathcal P_\rho\theta)\p_1^2\theta,
\end{equation}
\begin{equation}\label{eq:projected-temperature-times-high}
 [(\mathrm I-\mathcal P_\rho)\theta]\,\p_t\mathcal P_\rho\theta
  +[(\mathrm I-\mathcal P_\rho)\theta]\,\mathcal P_\rho(u\cdot\nabla\theta)
  +(\mathcal P_\rho u_2)(\mathrm I-\mathcal P_\rho)\theta
  =\eta[(\mathrm I-\mathcal P_\rho)\theta]\,\p_1^2\mathcal P_\rho\theta.
\end{equation}
We add~\eqref{eq:temperature-times-low} and~\eqref{eq:projected-temperature-times-high}, moving the transport terms to the right-hand side.
The time derivatives on the left combine to give
\[
\begin{aligned}
 &(\mathcal P_\rho\theta)\p_t\theta
 +[(\mathrm I-\mathcal P_\rho)\theta]
   \p_t\mathcal P_\rho\theta
 =\p_t\Bigl(
   \theta\mathcal P_\rho\theta
   -\frac{1}{2}(\mathcal P_\rho\theta)^2
 \Bigr).
\end{aligned}
\]
For the horizontal diffusion terms, the product rule gives
\[
\begin{aligned}
 \eta(\mathcal P_\rho\theta)\p_1^2\theta
  +\eta[(\mathrm I-\mathcal P_\rho)\theta]\,\p_1^2\mathcal P_\rho\theta
 &=\eta\p_1^2\Bigl(\theta\mathcal P_\rho\theta
  -\frac{1}{2}(\mathcal P_\rho\theta)^2\Bigr)
  -2\eta(\p_1\theta)(\p_1\mathcal P_\rho\theta)
  +\eta(\p_1\mathcal P_\rho\theta)^2\\
 &=\eta\p_1^2\Bigl(\theta\mathcal P_\rho\theta
  -\frac{1}{2}(\mathcal P_\rho\theta)^2\Bigr)
  -\eta(\p_1\mathcal P_\rho\theta)\p_1(2\theta-\mathcal P_\rho\theta).
\end{aligned}
\]
Substituting these identities into the sum of~\eqref{eq:temperature-times-low} and~\eqref{eq:projected-temperature-times-high}, we obtain
\begin{equation}\label{eq:flux-low-products}
\begin{aligned}
 u_2\mathcal P_\rho\theta
  +(\mathcal P_\rho u_2)(\mathrm I-\mathcal P_\rho)\theta
 =&-(\p_t-\eta\p_1^2)
   \Bigl(\theta\mathcal P_\rho\theta
         -\frac{1}{2}(\mathcal P_\rho\theta)^2\Bigr)-\eta(\p_1\mathcal P_\rho\theta)\p_1(2\theta-\mathcal P_\rho\theta)\\
 &-(\mathcal P_\rho\theta)(u\cdot\nabla\theta)
  -[(\mathrm I-\mathcal P_\rho)\theta]\,\mathcal P_\rho(u\cdot\nabla\theta).
\end{aligned}
\end{equation}
It remains to consider the product of the two high
vertical frequency components. By incompressibility,
\[
 \widehat{(\mathrm I-\mathcal P_\rho)u_2}
 =-\frac{\xi_1}{\xi_2}
   \widehat{(\mathrm I-\mathcal P_\rho)u_1},
 \qquad |\xi_2|>\rho.
\]
In particular, setting
$\psi=-\p_2^{-1}(\mathrm I-\mathcal P_\rho)u_1$,
we have
$\p_1\psi=(\mathrm I-\mathcal P_\rho)u_2$.
The product rule then gives
\begin{equation}\label{eq:flux-high-product}
\begin{aligned}
 [(\mathrm I-\mathcal P_\rho)u_2][(\mathrm I-\mathcal P_\rho)\theta]
 &= (\p_1\psi)(\mathrm I-\mathcal P_\rho)\theta\\
 &=\p_1[\psi(\mathrm I-\mathcal P_\rho)\theta]
   -\psi(\mathrm I-\mathcal P_\rho)\p_1\theta.
\end{aligned}
\end{equation}
The horizontal derivative in the first term
is handled by~\eqref{eq:fourth} with $k=1$,
while the second term involves $\p_1\theta$,
which is controlled by~\eqref{eq:basic-proof}.

Substituting~\eqref{eq:flux-low-products} and~\eqref{eq:flux-high-product}
into~\eqref{eq:vertical-products}, we obtain
\begin{equation}\label{eq:flux-split}
u_2\theta
=-(\p_t-\eta\p_1^2)
\Bigl(\theta\mathcal P_\rho\theta
-\frac{1}{2}(\mathcal P_\rho\theta)^2\Bigr)+\p_1[\psi(\mathrm I-\mathcal P_\rho)\theta]-(G_1+G_2+G_3+G_4),
\end{equation}
where
\[
\begin{aligned}
 G_1&=\eta(\p_1\mathcal P_\rho\theta)\p_1(2\theta-\mathcal P_\rho\theta),
 & G_2&=\psi(\mathrm I-\mathcal P_\rho)\p_1\theta,\\
 G_3&=(\mathcal P_\rho\theta)(u\cdot\nabla\theta),
 & G_4&=[(\mathrm I-\mathcal P_\rho)\theta]\mathcal P_\rho(u\cdot\nabla\theta).
\end{aligned}
\]
We integrate the first term in~\eqref{eq:flux-split} by parts in time
against $K_4(t-\tau)$. We include the case of $K_2$ for later use in
Subsection~\ref{sec:direction}.
The identity $K'=KA$ gives
\[
 (\p_s+\eta\xi_1^2)K_2(s)=\frac{\xi_1}{|\xi|}K_1(s),\qquad
 (\p_s+\eta\xi_1^2)K_4(s)=\frac{\xi_1}{|\xi|}K_3(s).
\]
The projection $\mathcal P_\rho$ is bounded on $L^2$ and $H^2$.
The regularity established at the beginning of Section~\ref{sec:proof}
and the Sobolev embedding $H^2(\R^2)\hookrightarrow L^\infty(\R^2)$ give
\[
 \theta\,\mathcal P_\rho\theta-\frac{1}{2}(\mathcal P_\rho\theta)^2\in W^{1,\infty}([\alpha,\beta],L^2).
\]
Thus, for $j=2,4$ and almost every $\xi$, integration by parts gives
\begin{equation}\label{eq:flux-ibp}
\begin{aligned}[t]
 &\int_\alpha^\beta K_j(t-\tau)(\p_\tau+\eta\xi_1^2)
 \Revision{\mathcal F}\Bigl[\theta\,\mathcal P_\rho\theta-\frac{1}{2}(\mathcal P_\rho\theta)^2\Bigr](\tau)\dd\tau\\
=&\left[K_j(t-\tau)
 \Revision{\mathcal F}\Bigl[\theta\,\mathcal P_\rho\theta-\frac{1}{2}(\mathcal P_\rho\theta)^2\Bigr](\tau)\right]_\alpha^\beta+\frac{\xi_1}{|\xi|}\int_\alpha^\beta K_{j-1}(t-\tau)
 \Revision{\mathcal F}\Bigl[\theta\,\mathcal P_\rho\theta-\frac{1}{2}(\mathcal P_\rho\theta)^2\Bigr](\tau)\dd\tau .
\end{aligned}
\end{equation}
For $J_{3,2}$, we take $j=4$ and multiply by $i\xi_2$.
The integral then has multiplier $i\frac{\xi_1\xi_2}{|\xi|}K_3$,
which is bounded in modulus by $|\xi_1 K_3|$.

To keep track of both $1+\tau$ in the bootstrap bound and
$1+t-\tau$ in~\eqref{eq:fourth}, we divide $[0,t]$ into dyadic intervals.
For $L=2^n$, $n=0,1,\ldots$, let $[\alpha,\beta]$ range over the
intervals of positive length of the form
\[
 \left[0,\frac{t}{2}\right]\cap[L-1,2L-1],
 \qquad
 \left[\frac{t}{2},t\right]\cap[1+t-2L,1+t-L].
\]
In either case,
\[
 \beta-\alpha\le L,\qquad 1+\alpha\ge L,\qquad 1+t-\beta\ge L,\qquad
 (1+\alpha)(1+t-\beta)\approx L(1+t).
\]
For $\tau\in[\alpha,\beta]$, \eqref{eq:slice} and~\eqref{eq:fourth} give
\[
 \left\||\xi_1|^k K_j(t-\tau)\wh f\right\|_{\OmegaMark{L^2(\Omega)}}
 \le C(1+t-\beta)^{-\frac{1}{4}}L^{-\frac{k}{2}} \left\|f\right\|_{\mix},
 \qquad j=3,4,\quad k=0,1.
\]
We take $k=0$ for the boundary terms and for each term in
$\sum_{j=1}^4 G_j$, and $k=1$ for
the integral in~\eqref{eq:flux-ibp} and the horizontal derivative
in~\eqref{eq:flux-split}. By Minkowski's inequality,
\begin{align}\label{eq:interval-flux}
 &(1+t-\beta)^{\frac{1}{4}}\left\|\xi_2\int_\alpha^\beta K_4(t-\tau)\wh{u_2\theta}(\tau)\dd\tau
      \right\|_{\OmegaMark{L^2(\Omega)}}\\
\le& C\sup_{\alpha\le\tau\le\beta}
 \Bigl\|\p_2\Bigl(\theta\,\mathcal P_\rho\theta-\frac{1}{2}(\mathcal P_\rho\theta)^2\Bigr)(\tau)\Bigr\|_{\mix}
       +C\sum_{j=1}^4\int_\alpha^\beta\|\p_2G_j(\tau)\|_{\mix}\dd\tau\notag\\
 &+CL^{-\frac{1}{2}}\int_\alpha^\beta
 \biggl(\Bigl\|\theta\,\mathcal P_\rho\theta-\frac{1}{2}(\mathcal P_\rho\theta)^2\Bigr\|_{\mix}
       +\|\p_2[\psi(\mathrm I-\mathcal P_\rho)\theta]\|_{\mix}\biggr)\dd\tau .\notag
\end{align}
Since the boundary terms are estimated separately, $\rho$ may vary
from one interval to the next.

Integrating~\eqref{eq:basic-proof} over any interval
$[\alpha,\beta]\subset[0,t]$ and using the bootstrap assumption
at time $\alpha$, we obtain
\begin{equation}\label{eq:short-dissipation}
 \sup_{\alpha\le\tau\le\beta}\|(u,\theta)(\tau)\|_{L^2}^2
 +\int_\alpha^\beta
 \bigl(\|\p_2u\|_{L^2}^2+\|\p_1\theta\|_{L^2}^2\bigr)\dd\tau\le CC_0^2\eps^2(1+\alpha)^{-\frac{1}{2}}.
\end{equation}
Interpolating between the $L^2$ and $H^2$ bounds in
\eqref{eq:short-dissipation} and~\eqref{eq:stability} gives
\begin{equation}\label{eq:short-vertical}
 \sup_{\alpha\le\tau\le\beta}\|\p_2\theta(\tau)\|_{L^2}
 \le C\sup_{\alpha\le\tau\le\beta}
 \bigl(\|\theta(\tau)\|_{L^2}
       \|\theta(\tau)\|_{H^2}\bigr)^{\frac{1}{2}}
 \le CC_0\eps(1+\alpha)^{-\frac{1}{8}}.
\end{equation}
Applying the Gagliardo--Nirenberg inequality in $x_2$ to $u$
and~\eqref{eq:derivslice} to control the supremum in $x_1$ for $\nabla\theta$,
we obtain
\begin{equation}\label{eq:oneslice}
\begin{aligned}
 \|u\cdot\nabla\theta\|_{L^2}^2
 &\le C\|u\|_{L^2_{x_1}L^\infty_{x_2}}^2
       \|\nabla\theta\|_{L^\infty_{x_1}L^2_{x_2}}^2\\
 &\le C\|u\|_{L^2}\|\p_2u\|_{L^2}
       \|\p_1\theta\|_{L^2}\|\theta\|_{H^2}.
\end{aligned}
\end{equation}
\revise{Integrating~\eqref{eq:oneslice} and using Young's inequality,
\eqref{eq:stability} and~\eqref{eq:short-dissipation}, we obtain}
\begin{equation}\label{eq:transport-window}
\begin{aligned}[t]
 \int_\alpha^\beta\|(u\cdot\nabla\theta)(\tau)\|_{L^2}^2\dd\tau
 &\le CC_0\eps^2(1+\alpha)^{-\frac{1}{4}}
 \int_\alpha^\beta\big(\|\p_2u\|_{L^2}^2+\|\p_1\theta\|_{L^2}^2\big)\dd\tau\\
 &\le CC_0^3\eps^4(1+\alpha)^{-\frac{3}{4}}.
\end{aligned}
\end{equation}
We now estimate the terms in~\eqref{eq:interval-flux} on each dyadic interval.
For $G_1$, \eqref{eq:bern-low-L2} and the Cauchy--Schwarz inequality in time give
\begin{equation}\label{eq:flux-e}
\begin{aligned}[t]
 \int_\alpha^\beta
 \|\p_2G_1\|_{\mix}\dd\tau
 \le& C\rho^{\frac{1}{2}}\left(\int_\alpha^\beta\|\p_1\theta\|_{L^2}^2\dd\tau\right)^{\frac{1}{2}}
 \left(\int_\alpha^\beta\|\p_1\theta\|_{H^1}^2\dd\tau\right)^{\frac{1}{2}}\\
\le& C\rho^{\frac{1}{2}}C_0^2\eps^2(1+\alpha)^{-\frac{1}{4}}.
\end{aligned}
\end{equation}
For $G_2$ and the last term in~\eqref{eq:interval-flux}, we apply
\eqref{eq:bern-high} to $u_1$ with $j=0,1$. Since $\rho\le1$
and $\beta-\alpha\le L$, we obtain
\begin{align}\label{eq:flux-f}
 &\int_\alpha^\beta\big(\|\p_2G_2\|_{\mix}
   +L^{-\frac{1}{2}}\|\p_2[\psi(\mathrm I-\mathcal P_\rho)\theta]\|_{\mix}\big)\dd\tau\\
\le& C\rho^{-\frac{3}{2}}\int_\alpha^\beta\|\p_2u\|_{L^2}
      \big(\|\p_1\theta\|_{H^1}+L^{-\frac{1}{2}}\|\theta\|_{H^1}\big)\dd\tau\notag\\
\le& C\rho^{-\frac{3}{2}}\left(\int_\alpha^\beta\|\p_2u\|_{L^2}^2\dd\tau\right)^{\frac{1}{2}}
 \left[\left(\int_\alpha^\beta\|\p_1\theta\|_{H^1}^2\dd\tau\right)^{\frac{1}{2}}
       +\sup_{\alpha\le\tau\le\beta}\|\theta(\tau)\|_{H^1}\right]\notag\\
\le& C\rho^{-\frac{3}{2}}C_0^2\eps^2(1+\alpha)^{-\frac{1}{4}}.\notag
\end{align}
In the last inequalities of~\eqref{eq:flux-e} and~\eqref{eq:flux-f},
we used~\eqref{eq:short-dissipation} and~\eqref{eq:stability}.

\revise{In both $G_3$ and $G_4$, the low-frequency factor yields a gain of
$\rho^{\frac{1}{2}}$.}
Indeed, the vertical Bernstein inequalities~\eqref{eq:bern-low-Linf}
and~\eqref{eq:bern-low-L2} with $j=0$ give, respectively,
\[
\begin{aligned}
 \|\mathcal P_\rho\theta\|_{L^\infty}
 &\le C\rho^{\frac{1}{2}}\|\theta\|_{L^\infty_{x_1}L^2_{x_2}},\\
 \|\mathcal P_\rho(u\cdot\nabla\theta)\|_{L^2_{x_1}L^\infty_{x_2}}
 &\le C\rho^{\frac{1}{2}}\|u\cdot\nabla\theta\|_{L^2}.
\end{aligned}
\]
\Revision{For the mixed norms needed to estimate $\p_2G_3$, the one-dimensional
Gagliardo--Nirenberg inequality and the Cauchy--Schwarz inequality in time give}
\begin{align*}
 \int_\alpha^\beta\big(\|u\|_{L^2_{x_1}L^\infty_{x_2}}^2+
                   \|\theta\|_{L^\infty_{x_1}L^2_{x_2}}^2\big)\dd\tau
 &\le C\int_\alpha^\beta
 \big(\|u\|_{L^2}\|\p_2u\|_{L^2}+\|\theta\|_{L^2}\|\p_1\theta\|_{L^2}\big)\dd\tau\\
 &\le CL^{\frac{1}{2}}\sup_{\alpha\le\tau\le\beta}\|(u,\theta)(\tau)\|_{L^2}
 \left(\int_\alpha^\beta\|(\p_2u,\p_1\theta)(\tau)\|_{L^2}^2\dd\tau\right)^{\frac{1}{2}}\\
 &\le CC_0^2\eps^2\left(\frac{L}{1+\alpha}\right)^{\frac{1}{2}},
\end{align*}
where we used $\beta-\alpha\le L$ and~\eqref{eq:short-dissipation}.

The term in $\p_2G_3$ containing $\p_2^2\theta$ satisfies
\[
 \|(\mathcal P_\rho\theta)u_2\p_2^2\theta\|_{\mix}
 \le \|\mathcal P_\rho\theta\|_{L^\infty}
      \|u_2\|_{L^2_{x_1}L^\infty_{x_2}}\|\p_2^2\theta\|_{L^2}.
\]
\Revision{The first two factors on the right lie in $L^2([\alpha,\beta])$ by the preceding
estimates, so the uniform $L^2$ bound for $\p_2^2\theta$ in~\eqref{eq:stability} suffices.}

To treat all the terms in $\p_2G_3$ together, we use
$\|fg\|_{\mix}\le\|f\|_{L^2_{x_1}L^\infty_{x_2}}\|g\|_{L^2}$.
The product rule and the one-dimensional Sobolev embedding
$H^1_{x_2}\hookrightarrow L^\infty_{x_2}$ applied to $\p_2u$ give
\begin{align*}
 \sum_{j=0}^1\int_\alpha^\beta
     \|\p_2^j(u\cdot\nabla\theta)(\tau)\|_{\mix}^2\dd\tau
 &\le C\int_\alpha^\beta
 \big(\|u\|_{L^2_{x_1}L^\infty_{x_2}}^2+
      \|\p_2u\|_{L^2_{x_1}L^\infty_{x_2}}^2\big)\|\theta\|_{H^2}^2\dd\tau\\
 &\le C\eps^2\left[ C_0^2\eps^2\left(\frac{L}{1+\alpha}\right)^{\frac{1}{2}}
           +\int_\alpha^\beta\|\p_2u\|_{H^1}^2\dd\tau\right]
 \le CC_0^2\eps^4,
\end{align*}
where the last inequality follows from~\eqref{eq:stability} and $L\le1+\alpha$.

We now apply the product rule and~\eqref{eq:bern-low-Linf} to $\p_2G_3$.
Since $\rho\le1$, the preceding estimates and the Cauchy--Schwarz
inequality in time give
\begin{equation}\label{eq:flux-a}
\begin{aligned}[t]
 &\thickspace \int_\alpha^\beta
   \|\p_2G_3(\tau)\|_{\mix}\dd\tau\\
 \le&\thickspace C\rho^{\frac{1}{2}}\int_\alpha^\beta
   \|\theta(\tau)\|_{L^\infty_{x_1}L^2_{x_2}}
   \Big(\rho\|(u\cdot\nabla\theta)(\tau)\|_{\mix}
        +\|\p_2(u\cdot\nabla\theta)(\tau)\|_{\mix}\Big)\dd\tau\\
 \le&\thickspace C\rho^{\frac{1}{2}}
   \left(\int_\alpha^\beta\|\theta(\tau)\|_{L^\infty_{x_1}L^2_{x_2}}^2\dd\tau\right)^{\frac{1}{2}}
   \sum_{j=0}^1\left(\int_\alpha^\beta
   \|\p_2^j(u\cdot\nabla\theta)(\tau)\|_{\mix}^2\dd\tau\right)^{\frac{1}{2}}\\
 \le&\thickspace C\rho^{\frac{1}{2}}C_0^3\eps^3
          \left(\frac{L}{1+\alpha}\right)^{\frac{1}{4}} .
\end{aligned}
\end{equation}
For $G_4$, we use~\eqref{eq:bern-low-L2} with $j=0,1$ and
$\rho\|(\mathrm I-\mathcal P_\rho)\theta\|_{L^2}\le\|\p_2\theta\|_{L^2}$.
Together with~\eqref{eq:short-vertical} and~\eqref{eq:transport-window}, this gives
\begin{equation}\label{eq:flux-b}
\begin{aligned}[t]
 &\thickspace \int_\alpha^\beta
   \|\p_2G_4(\tau)\|_{\mix}\dd\tau\\
 \le&\thickspace C\rho^{\frac{1}{2}}\int_\alpha^\beta
  \Big(\|\p_2\theta(\tau)\|_{L^2}
       +\rho\|(\mathrm I-\mathcal P_\rho)\theta(\tau)\|_{L^2}\Big)
       \|(u\cdot\nabla\theta)(\tau)\|_{L^2}\dd\tau\\
 \le&\thickspace C\rho^{\frac{1}{2}}
   \sup_{\alpha\le\tau\le\beta}\|\p_2\theta(\tau)\|_{L^2}
   (\beta-\alpha)^{\frac{1}{2}}
   \left(\int_\alpha^\beta\|(u\cdot\nabla\theta)(\tau)\|_{L^2}^2\dd\tau\right)^{\frac{1}{2}}\\
 \le&\thickspace C\rho^{\frac{1}{2}}L^{\frac{1}{2}}
     C_0\eps(1+\alpha)^{-\frac{1}{8}}\,
     C_0^{\frac{3}{2}}\eps^2(1+\alpha)^{-\frac{3}{8}}\\
 \le&\thickspace C\rho^{\frac{1}{2}}C_0^3\eps^3
          \left(\frac{L}{1+\alpha}\right)^{\frac{1}{2}} .
\end{aligned}
\end{equation}
For the two remaining terms, the product rule gives
\[
 \p_2\Bigl(\theta\,\mathcal P_\rho\theta-\frac{1}{2}(\mathcal P_\rho\theta)^2\Bigr)
 =(\mathcal P_\rho\theta)\p_2\theta
 +[(\mathrm I-\mathcal P_\rho)\theta]\p_2\mathcal P_\rho\theta.
\]
It follows from~\eqref{eq:bern-low-L2}, \eqref{eq:short-dissipation}
and~\eqref{eq:stability} that
\begin{equation}\label{eq:flux-c}
\begin{aligned}[t]
 &\sup_{\alpha\le\tau\le\beta}
 \Bigl\|\p_2\Bigl(\theta\,\mathcal P_\rho\theta-\frac{1}{2}(\mathcal P_\rho\theta)^2\Bigr)(\tau)\Bigr\|_{\mix}\\
 \le&\thickspace C\rho^{\frac{1}{2}}\sup_{\alpha\le\tau\le\beta}
 \big(\|\theta(\tau)\|_{L^2}\|\theta(\tau)\|_{H^1}\big)
 \le C\rho^{\frac{1}{2}}C_0^2\eps^2(1+\alpha)^{-\frac{1}{4}}
\end{aligned}
\end{equation}
 and
 \begin{equation}\label{eq:flux-d}
\begin{aligned}[t]
 &L^{-\frac{1}{2}}\int_\alpha^\beta
 \Bigl\|\theta\,\mathcal P_\rho\theta-\frac{1}{2}(\mathcal P_\rho\theta)^2\Bigr\|_{\mix}\dd\tau\\
 \le&\thickspace C\rho^{\frac{1}{2}}L^{-\frac{1}{2}}\int_\alpha^\beta\|\theta(\tau)\|_{L^2}^2\dd\tau
 \le C\rho^{\frac{1}{2}}C_0^2\eps^2\left(\frac{L}{1+\alpha}\right)^{\frac{1}{2}}.
\end{aligned}
\end{equation}
Substituting~\eqref{eq:flux-e}--\eqref{eq:flux-d}
into~\eqref{eq:interval-flux} and dividing by
$(1+t-\beta)^{\frac{1}{4}}$, we obtain, in view of
$C_0\eps\le1$ and $1\le L\le1+\alpha$,
\begin{align}\label{eq:flux-balanced}
 \left\|\xi_2\int_\alpha^\beta K_4(t-\tau)\wh{u_2\theta}(\tau)\dd\tau
 \right\|_{\OmegaMark{L^2(\Omega)}}
 \le&\thickspace \frac{C C_0^2\eps^2}{[(1+\alpha)(1+t-\beta)]^{\frac{1}{4}}}
       \big(\rho^{\frac{1}{2}}L^{\frac{1}{4}}+\rho^{-\frac{3}{2}}\big)\\
 \le&\thickspace C C_0^2\eps^2(1+t)^{-\frac{1}{4}}
       \big(\rho^{\frac{1}{2}}+\rho^{-\frac{3}{2}}L^{-\frac{1}{4}}\big).\notag
\end{align}
For fixed $\rho$, summing the first term in~\eqref{eq:flux-balanced}
over the time intervals would cost a factor of $\log(2+t)$.
Balancing the two terms in~\eqref{eq:flux-balanced} gives
\[
 \rho=L^{-\frac{1}{8}},\qquad
 \rho^{\frac{1}{2}}=\rho^{-\frac{3}{2}}L^{-\frac{1}{4}}=L^{-\frac{1}{16}}.
\]
As there are at most two intervals for each $L=2^n$, it follows that
\[
 \|J_{3,2}\|_{\OmegaMark{L^2(\Omega)}}
 \le C C_0^2\eps^2(1+t)^{-\frac{1}{4}}\sum_{n\ge0}2^{-\frac{n}{16}}.
\]
This proves~\eqref{eq:flux-goal}. Since $J_3=J_{3,1}+J_{3,2}$,
\Revision{the bounds for $J_{3,1}$ and $J_{3,2}$ together with~\eqref{eq:threeint} give}
\begin{equation}\label{eq:lowall}
 \sum_{j=2}^3\big(\|I_j\|_{\OmegaMark{L^2(\Omega)}}
             +\|J_j\|_{\OmegaMark{L^2(\Omega)}}\big)
 \le C C_0^2\eps^2 (1+t)^{-\frac{1}{4}},\qquad 1\le t\le T .
\end{equation}

\subsubsection{Estimates at high horizontal frequencies}
On $\Omega^c=\{\xi\in\R^2:|\xi_1|>1\}$, \eqref{eq:spectrum} gives
$\|K(s,\xi)\|\le Ce^{-\frac{cs}{\xi_1^2}}$. The decay deteriorates as
$|\xi_1|$ increases. To use the dissipation bound~\eqref{eq:window}
for the nonlinear terms, we take $s=\frac{t}{2}$ in~\eqref{eq:mild-v}--\eqref{eq:mild-theta}.
We estimate $N_1$ and $N_2$ on $\left[\frac{t}{2},t\right]$ first.
For $N_1$, write $u\cdot\nabla u=u_1\p_1u+u_2\p_2u$.
Applying the anisotropic product inequality~\eqref{eq:prod} to
$(\p_1u,u_1)$ and $(u_2,\p_2u)$
and using $\p_1u_1=-\p_2u_2$, we obtain
\begin{equation}\label{eq:nu0}
 \|u\cdot\nabla u\|_{L^2}^2\le C\|u\|_{L^2}\,\|\p_2u\|_{L^2}\,
                   \|\nabla u\|_{L^2}\,\|\p_1\p_2u\|_{L^2} .
\end{equation}
We estimate $\nabla u$ pointwise in time and $\p_1\p_2u$ in
$L^2$ in time. Interpolation, the bootstrap assumption,
\eqref{eq:window} and~\eqref{eq:stability} give
\begin{align*}
 \sup_{\frac{t}{2}\le\tau\le t}\|\nabla u(\tau)\|_{L^2}^2
 &\le C\sup_{\frac{t}{2}\le\tau\le t}
   \big(\|u(\tau)\|_{L^2}\|u(\tau)\|_{H^2}\big)
 \le CC_0\eps^2(1+t)^{-\frac{1}{4}},\\
 \int_{\frac{t}{2}}^t\|\p_1\p_2u\|_{L^2}^2\dd\tau
 &\le\left(\int_{\frac{t}{2}}^t\|\p_2u\|_{L^2}^2\dd\tau\right)^{\frac{1}{2}}
 \left(\int_{\frac{t}{2}}^t\|\p_2u\|_{H^2}^2\dd\tau\right)^{\frac{1}{2}}\\
 &\le CC_0\eps^2(1+t)^{-\frac{1}{4}}.
\end{align*}
In~\eqref{eq:nu0}, \Revision{we take the supremum of the product
$\|u\|_{L^2}\|\nabla u\|_{L^2}$ over $[\frac{t}{2},t]$} and apply the Cauchy--Schwarz inequality in time to the other two factors. By~\eqref{eq:window},
\begin{align*}
 \int_{\frac{t}{2}}^t\|N_1(\tau)\|_{L^2_\xi}^2\dd\tau
 &\le C\sup_{\frac{t}{2}\le s\le t}\big(\|u(s)\|_{L^2}\|\nabla u(s)\|_{L^2}\big)
  \left(\int_{\frac{t}{2}}^t\|\p_2u\|_{L^2}^2\dd\tau\right)^{\frac{1}{2}}
  \left(\int_{\frac{t}{2}}^t\|\p_1\p_2u\|_{L^2}^2\dd\tau\right)^{\frac{1}{2}}\\
 &\le C\big(C_0\eps (1+t)^{-\frac{1}{4}}\big)^2
         \big(C_0^{\frac{1}{2}}\eps (1+t)^{-\frac{1}{8}}\big)^2
 = CC_0^3\eps^4 (1+t)^{-\frac{3}{4}}.
\end{align*}
Since $N_2=-\wh{u\cdot\nabla\theta}$, Plancherel's identity
and~\eqref{eq:transport-window} with $\alpha=\frac{t}{2}$ and $\beta=t$
give the same bound for $N_2$. Taking square roots, we obtain
\begin{equation}\label{eq:Nlate}
 \left(\int_{\frac{t}{2}}^t\|N_1(\tau)\|_{L^2_\xi}^2\dd\tau\right)^{\frac{1}{2}}
 +\left(\int_{\frac{t}{2}}^t\|N_2(\tau)\|_{L^2_\xi}^2\dd\tau\right)^{\frac{1}{2}}
 \le CC_0^{\frac{3}{2}}\eps^2 (1+t)^{-\frac{3}{8}} .
\end{equation}
For almost every $\xi\in\Omega^c$, we apply the
Cauchy--Schwarz inequality in time to each of the two integrals
over $\left[\frac{t}{2},t\right]$. By~\eqref{eq:spectrum}, for $j=1,3$,
\begin{align*}
 &\left|\int_{\frac{t}{2}}^t
   \big(K_j(t-\tau)N_1(\tau,\xi)+K_{j+1}(t-\tau)N_2(\tau,\xi)\big)\dd\tau\right|\\
\le& C\left(\int_0^{\frac{t}{2}}e^{-\frac{2cs}{\xi_1^2}}\dd s\right)^{\frac{1}{2}}
   \left(\int_{\frac{t}{2}}^t\big(|N_1(\tau,\xi)|^2+|N_2(\tau,\xi)|^2\big)\dd\tau\right)^{\frac{1}{2}}\\
\le& C|\xi_1|\left(\int_{\frac{t}{2}}^t
        \big(|N_1(\tau,\xi)|^2+|N_2(\tau,\xi)|^2\big)\dd\tau\right)^{\frac{1}{2}} .
\end{align*}
\Revision{For $R\ge1$,} the preceding estimate and
\eqref{eq:Nlate} bound \Revision{the $L^2(1<|\xi_1|\le R)$ norm of each
Duhamel integral} by
$C C_0^{\frac{3}{2}}\eps^2 R (1+t)^{-\frac{3}{8}}$.
On $|\xi_1|>R$, the $H^2$ bound gives $C\eps R^{-2}$ for the
solution. Both bounds have the required decay when
\[
 R (1+t)^{-\frac{3}{8}}=R^{-2}=(1+t)^{-\frac{1}{4}},
 \qquad R=(1+t)^{\frac{1}{8}} .
\]
Since $1+t\le2t$, on $1<|\xi_1|\le R$ we have
$e^{-\frac{ct}{2\xi_1^2}}\le e^{-\frac{c(1+t)^{\frac{3}{4}}}{4}}$. Taking the $L^2$ norm
in Duhamel's formula and using $|v|=|\wh u|$,
\eqref{eq:stability} and~\eqref{eq:Nlate}, we obtain
\begin{align*}
 \|(\wh u,\wh\theta)(t)\|_{L^2(1<|\xi_1|\le R)}
 \le&\thickspace C\eps e^{-\frac{c(1+t)^{\frac{3}{4}}}{4}}
       +C C_0^{\frac{3}{2}}\eps^2 R\,(1+t)^{-\frac{3}{8}}\\
 \le&\thickspace C(\eps+C_0^{\frac{3}{2}}\eps^2)(1+t)^{-\frac{1}{4}} .
\end{align*}
For $|\xi_1|>R$, we have $1\le R^{-2}\xi_1^2$.
Hence, by~\eqref{eq:stability} and Plancherel's identity,
\begin{align*}
 \|(\wh u,\wh\theta)(t)\|_{L^2(|\xi_1|>R)}
 \le&\thickspace R^{-2}\|\xi_1^2(\wh u,\wh\theta)(t)\|_{L^2_\xi}\\
 \le&\thickspace C(1+t)^{-\frac{1}{4}}\|(u,\theta)(t)\|_{H^2}
 \le C\eps (1+t)^{-\frac{1}{4}} .
\end{align*}
Adding the bounds on the two frequency regions gives
\begin{equation}\label{eq:highdirect}
 \|(\wh u,\wh\theta)(t)\|_{L^2(\Omega^c)}
 \le C(\eps+C_0^{\frac{3}{2}}\eps^2)(1+t)^{-\frac{1}{4}},
 \qquad 1\le t\le T.
\end{equation}

\subsubsection{Conclusion of the bootstrap argument}
For $1\le t\le T$, we combine~\eqref{eq:databounds} and~\eqref{eq:lowall}
on $\OmegaMark{\Omega}$ with~\eqref{eq:highdirect} on $\Omega^c$.
Plancherel's identity then gives
\begin{align*}
 \|(u,\theta)(t)\|_{L^2}
 \le&\thickspace C\left(
 \|(v,\wh\theta)(t)\|_{\OmegaMark{L^2(\Omega)}}
 +\|(v,\wh\theta)(t)\|_{L^2(\Omega^c)}\right)\\
 \le&\thickspace C\bigl(\eps+C_0^2\eps^2
 +C_0^{\frac{3}{2}}\eps^2\bigr)(1+t)^{-\frac{1}{4}}.
\end{align*}
Together with~\eqref{eq:basic-proof} for $0\le t\le1$
and the fact that $C_0\ge1$, this yields
\[
 \sup_{0\le t\le T}(1+t)^{\frac{1}{4}}
 \|(u,\theta)(t)\|_{L^2}
 \le C\eps(1+C_0^2\eps).
\]
Choosing $C_0>4C+2$ and then $\eps_0$ sufficiently small
so that $C_0^2\eps_0\le1$, we have
\[
 \sup_{0\le t\le T}(1+t)^{\frac{1}{4}}
 \|(u,\theta)(t)\|_{L^2}
 \le 2C\eps<\frac{C_0\eps}{2}.
\]
This closes the bootstrap argument and proves
\eqref{eq:l2upper} for all $t\ge0$ by continuity.

For the lower bounds in Subsection~\ref{sec:decay},
we estimate the difference between $\theta$ and $\theta^\Lin$.
By~\eqref{eq:sixt},
$\wh\theta-\wh{\theta^\Lin}=J_2+J_3$.
For $t\ge1$, it follows from~\eqref{eq:lowall},
with $C_0$ now fixed, that
\[
 \|J_2(t)+J_3(t)\|_{\OmegaMark{L^2(\Omega)}}
 \le C\eps^2(1+t)^{-\frac{1}{4}}.
\]
For $0\le t\le1$, we use~\eqref{eq:contract},
Plancherel's identity and~\eqref{eq:stability} to obtain
\[
 \|J_2(t)+J_3(t)\|_{L^2_\xi}
 \le C\int_0^t \|u(\tau)\|_{L^\infty}
       \|\nabla(u,\theta)(\tau)\|_{L^2}\dd\tau
 \le C\eps^2t.
\]
Combining the two estimates, we obtain, for all $t\ge0$,
\begin{equation}\label{eq:strip}
 \|\wh\theta(t)-\wh{\theta^\Lin}(t)\|_{\OmegaMark{L^2(\Omega)}}
 \le C\eps^2(1+t)^{-\frac{1}{4}} .
\end{equation}
\subsection{Decay of the first derivatives}\label{sec:direction}
We prove~\eqref{eq:sharpderivatives} and~\eqref{eq:upper} in turn.
In view of~\eqref{eq:stability}, it suffices to consider $t\ge4$.
\subsubsection{\texorpdfstring{Decay of $\p_2u$ and $\p_1\theta$}{Decay of the vertical derivative of velocity and the horizontal derivative of temperature}}
For convenience, we reuse the notation $I_j$ and $J_j$ for the terms
in the differentiated Duhamel formulas below.
Taking $s=\frac{t}{2}$ in~\eqref{eq:mild-v}--\eqref{eq:mild-theta} and multiplying the two
equations by $\xi_2$ and $\xi_1$, respectively, we obtain
\begin{align*}
 \xi_2v(t)
 &=\underbrace{\xi_2 K_1\left(\frac{t}{2}\right)v\left(\frac{t}{2}\right)
       +\xi_2 K_2\left(\frac{t}{2}\right)\wh\theta\left(\frac{t}{2}\right)}_{I_1}\\*
 &\quad+\underbrace{\int_{\frac{t}{2}}^t\xi_2 K_1(t-\tau)N_1(\tau)\dd\tau}_{I_2}
       +\underbrace{\int_{\frac{t}{2}}^t\xi_2 K_2(t-\tau)N_2(\tau)\dd\tau}_{I_3},\\[4pt]
 \xi_1\wh\theta(t)
 &=\underbrace{\xi_1 K_3\left(\frac{t}{2}\right)v\left(\frac{t}{2}\right)
       +\xi_1 K_4\left(\frac{t}{2}\right)\wh\theta\left(\frac{t}{2}\right)}_{J_1}\\*
 &\quad+\underbrace{\int_{\frac{t}{2}}^t\xi_1 K_3(t-\tau)N_1(\tau)\dd\tau}_{J_2}
       +\underbrace{\int_{\frac{t}{2}}^t\xi_1 K_4(t-\tau)N_2(\tau)\dd\tau}_{J_3}.
\end{align*}
Since $|v|=|\wh u|$, \eqref{eq:first-rows}, Plancherel's identity
and~\eqref{eq:l2upper} give
\begin{align*}
 \|I_1\|_{L^2_\xi}+\|J_1\|_{L^2_\xi}
 \le&\thickspace C\left(\frac{t}{2}\right)^{-\frac{1}{2}}
   \left\|(v,\wh\theta)\left(\frac{t}{2}\right)\right\|_{L^2_\xi}\\
 \le&\thickspace C(1+t)^{-\frac{1}{2}}\left\|(u,\theta)\left(\frac{t}{2}\right)\right\|_{L^2}\\
 \le&\thickspace C\eps (1+t)^{-\frac{1}{2}}\left(1+\frac{t}{2}\right)^{-\frac{1}{4}}
 \le C\eps (1+t)^{-\frac{3}{4}} .
\end{align*}
Integrating~\eqref{eq:basic-proof} over $\left[\frac{t}{4},t\right]$
and using~\eqref{eq:l2upper}, we obtain
\begin{equation}\label{eq:amean}
 \int_{\frac{t}{4}}^t\|(\p_2u,\p_1\theta)(\tau)\|_{L^2}^2\dd \tau
 \le C\|(u,\theta)\left(\frac{t}{4}\right)\|_{L^2}^2
 \le C\eps^2(1+t)^{-\frac{1}{2}}.
\end{equation}
By~\eqref{eq:tt} with $j=1$ and Plancherel's identity,
\[
 \|I_2\|_{L^2_\xi}+\|J_2\|_{L^2_\xi}
 \le C\left(\int_{\frac{t}{2}}^t\|N_1(\tau)\|_{L^2_\xi}^2\dd\tau\right)^{\frac{1}{2}}
 \le C\left(\int_{\frac{t}{2}}^t\|(u\cdot\nabla u)(\tau)\|_{L^2}^2\dd\tau\right)^{\frac{1}{2}} .
\]
Integrating~\eqref{eq:nu0} and applying the Cauchy--Schwarz inequality
in time together with~\eqref{eq:l2upper} and~\eqref{eq:stability}, we obtain
\begin{equation}\label{eq:local-d}
\begin{aligned}[t]
 &\thickspace \int_{\frac{t}{2}}^t\|(u\cdot\nabla u)(\tau)\|_{L^2}^2\dd \tau\\
 \le&\thickspace C\int_{\frac{t}{2}}^t\|u(\tau)\|_{L^2}\|\p_2u(\tau)\|_{L^2}
                 \|\nabla u(\tau)\|_{L^2}\|\p_1\p_2u(\tau)\|_{L^2}\dd \tau\\
 \le&\thickspace C\eps (1+t)^{-\frac{1}{4}}\sup_{\frac{t}{2}\le \tau\le t}\|\p_2u(\tau)\|_{L^2}
             \int_{\frac{t}{2}}^t\|\nabla u(\tau)\|_{L^2}\|\p_1\p_2u(\tau)\|_{L^2}\dd \tau\\
 \le&\thickspace C\eps (1+t)^{-\frac{1}{4}}\sup_{\frac{t}{2}\le \tau\le t}\|\p_2u(\tau)\|_{L^2}
    \left(\int_{\frac{t}{2}}^t\|\nabla u(\tau)\|_{L^2}^2\dd \tau\right)^{\frac{1}{2}}
    \left(\int_{\frac{t}{2}}^t\|\p_1\p_2u(\tau)\|_{L^2}^2\dd \tau\right)^{\frac{1}{2}}\\
 \le&\thickspace C\eps^2 (1+t)^{-\frac{1}{4}}\sup_{\frac{t}{2}\le \tau\le t}\|\p_2u(\tau)\|_{L^2}
    \left(\int_{\frac{t}{2}}^t\|\p_1\p_2u(\tau)\|_{L^2}^2\dd \tau\right)^{\frac{1}{2}} .
\end{aligned}
\end{equation}
Although~\eqref{eq:stability} controls the last integral in~\eqref{eq:local-d},
it gives no explicit rate of decay. With $C_0$ now fixed, the
interpolation argument following~\eqref{eq:nu0} yields
\[
 \int_{\frac{t}{2}}^t\|\p_1\p_2u(\tau)\|_{L^2}^2\dd\tau
 \le C\eps^2(1+t)^{-\frac{1}{4}}.
\]
Substituting this bound into~\eqref{eq:local-d} and taking square roots, we obtain
\[
 \|I_2\|_{L^2_\xi}+\|J_2\|_{L^2_\xi}
 \le C\eps^{\frac{3}{2}}(1+t)^{-\frac{3}{16}}
 \sup_{\frac{t}{2}\le\tau\le t}\|\p_2u(\tau)\|_{L^2}^{\frac{1}{2}}.
\]
Even the target bound $\|\p_2u(\tau)\|_{L^2}\le C\eps(1+\tau)^{-\frac{3}{4}}$
would yield only $C\eps^2(1+t)^{-\frac{9}{16}}$ on the right.
To improve the estimate for the time integral of $\|\p_1\p_2u\|_{L^2}^2$,
we derive an energy estimate for the horizontal derivatives.

\begin{proposition}[Transport estimates]\label{prop:transport}
Under the assumptions of Theorem~\ref{thm:main}\,\textup{(i)},
let $t\ge4$. Then
\begin{equation}\label{eq:yfinal}
 \|\p_1u(t)\|_{L^2}^2
 +\int_{\frac{t}{2}}^t\|\p_1\p_2u(\tau)\|_{L^2}^2\dd\tau
 \le C\eps^2(1+t)^{-1}
     +C\eps^3(1+t)^{-\frac{1}{2}}\sup_{\frac{t}{4}\le s\le t}\|(\p_2u,\p_1\theta)(s)\|_{L^2},
\end{equation}
\begin{align}
 \left(\int_{\frac{t}{2}}^t\|(u\cdot\nabla u)(\tau)\|_{L^2}^2\dd \tau\right)^{\frac{1}{2}}
 \le&\thickspace C\eps \big(\eps (1+t)^{-\frac{3}{4}}+\sup_{\frac{t}{4}\le s\le t}\|(\p_2u,\p_1\theta)(s)\|_{L^2}\big),\label{eq:nt}\\
 \|(u\cdot\nabla\theta)(\tau)\|_{L^2}
 \le&\thickspace C\eps (1+t)^{-\frac{1}{8}}\|(\p_2u,\p_1\theta)(\tau)\|_{L^2},
 \qquad \frac{t}{2}\le\tau\le t.\label{eq:nth}
\end{align}
\end{proposition}
\begin{proof}
Testing the velocity and temperature equations against $-\p_1^2u$
and $-\p_1^2\theta$, respectively, we obtain after cancellation
of the coupling terms
\begin{align*}
 &\thickspace \frac{1}{2}\frac{\mathrm d}{\mathrm d\tau}\|\p_1(u,\theta)\|_{L^2}^2
    +\nu\|\p_1\p_2u\|_{L^2}^2+\eta\|\p_1^2\theta\|_{L^2}^2\\
 =&\thickspace -\langle\p_1u\cdot\nabla u,\p_1u\rangle
     +\langle\p_1(u_1\theta),\p_1^2\theta\rangle
     +\langle\p_2(u_2\theta),\p_1^2\theta\rangle .
\end{align*}
Expanding $\p_2(u_2\theta)$ in the last term produces $u_2\p_2\theta$,
but the dissipation on the left does not control $\p_2\theta$.
We therefore regularize the temperature test function in $x_2$.
Fix $0<\mu<\frac{\sqrt{\nu\eta}}{4}$ depending only on $\nu$ and $\eta$, and set
\[
\mathcal{J}=(1-\mu\partial_2^2)^{-\frac12},\qquad
\widehat{\mathcal{J}f}(\xi)=\frac{\widehat{f}(\xi)}{\sqrt{1+\mu\xi_2^2}}.
\]
Since \(\frac{|\xi_2|}{\sqrt{1+\mu\xi_2^2}}\le \mu^{-\frac12}\), Plancherel's theorem yields
\[
\|\mathcal{J}f\|_{L^2}\le \|f\|_{L^2},\qquad
\|\mathcal{J}\partial_2 f\|_{L^2}\le \mu^{-\frac12}\|f\|_{L^2}.
\]
Testing the equations against $-\p_1^2u$ and $-\mathcal J^2\p_1^2\theta$
now allows us to bound $\|\mathcal J\p_2(u_2\theta)\|_{L^2}$ by
$\mu^{-\frac{1}{2}}\|u_2\theta\|_{L^2}$, at the cost of a remainder
in the coupling terms. Both energy identities follow by frequency
truncation, since $\p_\tau(u,\theta)$ and $\nabla^2(u,\theta)$ belong to
$L^\infty_{\mathrm{loc}}([0,\infty);L^2)$.
Using $\nabla\cdot u=0$, we obtain for almost every $\tau$
\begin{align*}
 &\thickspace \frac{1}{2}\frac{\mathrm d}{\mathrm d\tau}\|\p_1(u,\mathcal J\theta)\|_{L^2}^2
   +\nu\|\p_1\p_2u\|_{L^2}^2+\eta\|\mathcal J\p_1^2\theta\|_{L^2}^2\\
 =&\thickspace \langle(1-\mathcal J^2)\p_1\theta,\p_1u_2\rangle
     -\langle\p_1u\cdot\nabla u,\p_1u\rangle
     +\langle \mathcal J(u\cdot\nabla\theta),\mathcal J\p_1^2\theta\rangle .
\end{align*}
Since $\wh u_2=\frac{\xi_1}{|\xi|}v$ and $1-\mathcal J^2$ has symbol
$\frac{\mu\xi_2^2}{1+\mu\xi_2^2}$, the modulus of the multiplier in the coupling term satisfies
\[
 \frac{\mu |\xi_1|^3\xi_2^2}{|\xi|(1+\mu\xi_2^2)}
 =\mu|\xi_1\xi_2|\frac{\xi_1^2}{\sqrt{1+\mu \xi_2^2}}
             \frac{|\xi_2|}{|\xi|\sqrt{1+\mu \xi_2^2}}
 \le\mu |\xi_1\xi_2|\frac{\xi_1^2}{\sqrt{1+\mu \xi_2^2}} .
\]
Plancherel's identity, the Cauchy--Schwarz inequality and Young's inequality give
\begin{align*}
 \big|\langle(1-\mathcal J^2)\p_1\theta,\p_1u_2\rangle\big|
 &\le \mu\|\p_1\p_2u\|_{L^2}\,\|\mathcal J\p_1^2\theta\|_{L^2}\\
 &\le \frac{\nu}{8}\|\p_1\p_2u\|_{L^2}^2
       +\frac{\eta}{8}\|\mathcal J\p_1^2\theta\|_{L^2}^2,
\end{align*}
where \Revision{$\frac{2\mu^2}{\nu}\le\frac{\eta}{8}$} by the choice of $\mu$.
For the velocity transport term, $\p_1u_1=-\p_2u_2$ and~\eqref{eq:prod} give
\begin{align*}
 \big|\langle\p_1u\cdot\nabla u,\p_1u\rangle\big|
 =&\thickspace \left|\int_{\R^2}\big((\p_1u_1)^3
          +(\p_1u_1)(\p_1u_2)(\p_2u_1)\big)\dd x\right|\\
 \le&\thickspace C\|\p_1u\|_{L^2}^{\frac{1}{2}}\|\p_2u\|_{L^2}^{\frac{3}{2}}
 \|\p_1\p_2u\|_{L^2}.
\end{align*}
By Young's inequality and~\eqref{eq:stability}, this is bounded by
$\frac{\nu}{8}\|\p_1\p_2u\|_{L^2}^2+C\eps\|\p_2u\|_{L^2}^3$.

For the temperature transport term, we use $\nabla\cdot u=0$ to write
\[
 u\cdot\nabla\theta
 =(\p_1u_1)\theta+u_1\p_1\theta+\p_2(u_2\theta).
\]
The bounds for $\mathcal J$ and $\mathcal J\p_2$ yield
\[
 \|\mathcal J(u\cdot\nabla\theta)\|_{L^2}
 \le \|(\p_1u_1)\theta\|_{L^2}+\|u_1\p_1\theta\|_{L^2}
       +\frac{1}{\sqrt\mu}\|u_2\theta\|_{L^2}.
\]
Since $\p_1u_1=-\p_2u_2$, the anisotropic product inequality~\eqref{eq:prod} gives
\begin{align*}
 \|(\p_1u_1)\theta\|_{L^2}^2
 \le&\thickspace C\|\p_2u_2\|_{L^2}\,\|\p_2^2u_2\|_{L^2}\,\|\theta\|_{L^2}\,\|\p_1\theta\|_{L^2},\\
 \|u_1\p_1\theta\|_{L^2}^2
 \le&\thickspace C\|u_1\|_{L^2}\,\|\p_2u_1\|_{L^2}\,\|\p_1\theta\|_{L^2}\,\|\p_1^2\theta\|_{L^2},\\
 \|u_2\theta\|_{L^2}^2
 \le&\thickspace C\|u\|_{L^2}\,\|\theta\|_{L^2}\,\|\p_2u\|_{L^2}\,\|\p_1\theta\|_{L^2} .
\end{align*}
For $\frac{t}{4}\le\tau\le t$, the Cauchy--Schwarz inequality
and Young's inequality give
\begin{align*}
 \big|\langle\mathcal J(u\cdot\nabla\theta),\mathcal J\p_1^2\theta\rangle\big|
 &\le \frac{\eta}{8}\|\mathcal J\p_1^2\theta\|_{L^2}^2
       +\frac{2}{\eta}\|\mathcal J(u\cdot\nabla\theta)\|_{L^2}^2\\*
 &\le \frac{\eta}{8}\|\mathcal J\p_1^2\theta\|_{L^2}^2
       +C\eps (1+t)^{-\frac{1}{4}}\|(\p_2u,\p_1\theta)\|_{L^2}^2
       \big(\eps (1+t)^{-\frac{1}{4}}+\|(\p_2u,\p_1\theta)\|_{H^1}\big).
\end{align*}
Here we used~\eqref{eq:l2upper} and bounded $\|\p_2^2u_2\|_{L^2}$
and $\|\p_1^2\theta\|_{L^2}$ by $\|(\p_2u,\p_1\theta)\|_{H^1}$.
Inserting the three estimates into the regularized energy identity
and dropping the remaining temperature dissipation, we obtain
\begin{equation}\label{eq:ydif}
\begin{aligned}[t]
 &\thickspace \frac{\mathrm d}{\mathrm d\tau}\|\p_1(u,\mathcal J\theta)\|_{L^2}^2
      +\frac{1}{C}\|\p_1\p_2u\|_{L^2}^2\\
 \le&\thickspace C\eps\|\p_2u\|_{L^2}^3
       + C\eps^2(1+t)^{-\frac{1}{2}}\|(\p_2u,\p_1\theta)\|_{L^2}^2
       + C\eps (1+t)^{-\frac{1}{4}}\|(\p_2u,\p_1\theta)\|_{L^2}^2
              \|(\p_2u,\p_1\theta)\|_{H^1}.
\end{aligned}
\end{equation}
We integrate~\eqref{eq:ydif} from $s$ to $t$ and average over
$s\in[\frac{t}{4},\frac{t}{2}]$. By~\eqref{eq:stability}, the average of
$\|\p_1(u,\mathcal J\theta)(s)\|_{L^2}^2$ is at most $C\eps^2(1+t)^{-1}$.
For the last term in~\eqref{eq:ydif}, the Cauchy--Schwarz inequality
in time, \eqref{eq:amean} and~\eqref{eq:stability} give
\begin{align*}
 &\int_{\frac{t}{4}}^t \|(\p_2u,\p_1\theta)\|_{L^2}^2
                      \|(\p_2u,\p_1\theta)\|_{H^1}\dd\tau\\
 \le& \sup_{\frac{t}{4}\le s\le t}\|(\p_2u,\p_1\theta)(s)\|_{L^2}
 \left(\int_{\frac{t}{4}}^t\|(\p_2u,\p_1\theta)\|_{L^2}^2\dd\tau\right)^{\frac{1}{2}}
 \left(\int_{\frac{t}{4}}^t\|(\p_2u,\p_1\theta)\|_{H^1}^2\dd\tau\right)^{\frac{1}{2}}\\
 \le& C\eps^2(1+t)^{-\frac{1}{4}}
 \sup_{\frac{t}{4}\le s\le t}\|(\p_2u,\p_1\theta)(s)\|_{L^2}.
\end{align*}
Since $[\frac{t}{2},t]\subseteq[s,t]\subseteq[\frac{t}{4},t]$,
applying~\eqref{eq:amean} to the first two terms on the right
of~\eqref{eq:ydif} yields
\[
 \|\p_1(u,\mathcal J\theta)(t)\|_{L^2}^2
 +\frac{1}{C}\int_{\frac{t}{2}}^t\|\p_1\p_2u\|_{L^2}^2\dd\tau
 \le C\eps^2(1+t)^{-1}
 +C\eps^3(1+t)^{-\frac{1}{2}}\sup_{\frac{t}{4}\le s\le t}\|(\p_2u,\p_1\theta)(s)\|_{L^2}.
\]
Dropping $\|\mathcal J\p_1\theta(t)\|_{L^2}^2$ proves~\eqref{eq:yfinal}.
In particular, since $\eps\le1$ and $t\ge4$,
\[
 \int_{\frac{t}{2}}^t\|\p_1\p_2u(\tau)\|_{L^2}^2\dd \tau
 \le C\eps (1+t)^{-\frac{1}{4}}\big(\eps (1+t)^{-\frac{3}{4}}+\sup_{\frac{t}{4}\le s\le t}\|(\p_2u,\p_1\theta)(s)\|_{L^2}\big) .
\]
Substituting this estimate into~\eqref{eq:local-d}, we find
\begin{align*}
 &\int_{\frac{t}{2}}^t\|(u\cdot\nabla u)(\tau)\|_{L^2}^2\dd \tau\\*
 \le&\thickspace C\eps^2\sup_{\frac{t}{2}\le s\le t}\|\p_2u(s)\|_{L^2}
       \big(\eps (1+t)^{-\frac{3}{4}}\big)^{\frac{1}{2}}\big(\eps (1+t)^{-\frac{3}{4}}+\sup_{\frac{t}{4}\le s\le t}\|(\p_2u,\p_1\theta)(s)\|_{L^2}\big)^{\frac{1}{2}}\\
 \le&\thickspace C\eps^2\big(\eps (1+t)^{-\frac{3}{4}}+\sup_{\frac{t}{4}\le s\le t}\|(\p_2u,\p_1\theta)(s)\|_{L^2}\big)^2 .
\end{align*}
This proves~\eqref{eq:nt}. Estimate~\eqref{eq:nth} follows
from~\eqref{eq:oneslice}, \eqref{eq:l2upper},
\eqref{eq:stability} and Young's inequality.
\end{proof}
\Revision{For $I_2$ and $J_2$, \eqref{eq:nt} gives}
\[
 \|I_2\|_{L^2_\xi}+\|J_2\|_{L^2_\xi}
 \le C\eps\big(\eps (1+t)^{-\frac{3}{4}}+\sup_{\frac{t}{4}\le s\le t}\|(\p_2u,\p_1\theta)(s)\|_{L^2}\big).
\]
For $I_3$ and $J_3$, \eqref{eq:tt} with $j=2$ and~\eqref{eq:Nlate}
give only $C\eps^2(1+t)^{-\frac{3}{8}}$. To obtain the rate $(1+t)^{-\frac{3}{4}}$,
we split both integrals at $t-1$.
On $[t-1,t]$, \Revision{\eqref{eq:first-rows} and~\eqref{eq:nth} give}
\begin{align*}
 &\left\|\int_{t-1}^t\xi_2 K_2(t-\tau)N_2(\tau)\dd\tau\right\|_{L^2_\xi}
 +\left\|\int_{t-1}^t\xi_1 K_4(t-\tau)N_2(\tau)\dd\tau\right\|_{L^2_\xi}\\
\le& C\int_{t-1}^t(t-\tau)^{-\frac{1}{2}}\|(u\cdot\nabla\theta)(\tau)\|_{L^2}\dd\tau\\
\le& C\eps (1+t)^{-\frac{1}{8}}
 \sup_{t-1\le s\le t}\|(\p_2u,\p_1\theta)(s)\|_{L^2}.
\end{align*}
On $\left[\frac{t}{2},t-1\right]$, we substitute~\eqref{eq:flux-split}
with $\rho=1$ into the expression for $N_2$ in~\eqref{eq:fourier} to obtain
\begin{equation}\label{eq:deriv-flux}
 N_2=-i\xi_1\Revision{\mathcal F}\bigl[u_1\theta+\p_2(\psi(\mathrm I-\mathcal P_1)\theta)\bigr]
       +i\xi_2\sum_{j=1}^4\wh{G_j}
       +i\xi_2(\p_\tau+\eta\xi_1^2)\Revision{\mathcal F}\Bigl[\theta\,\mathcal P_1\theta-\frac{1}{2}(\mathcal P_1\theta)^2\Bigr] .
\end{equation}
The factor $\xi_1$ in the first term of~\eqref{eq:deriv-flux} allows us
to use~\eqref{eq:second-rows}, and $(t-\tau)^{-1}$ is uniformly bounded
in $L^{\frac{4}{3}}([\frac{t}{2},t-1])$. Estimate~\eqref{eq:tt} applies
directly to the integrals involving the $G_j$ and, after integration
by parts in time, to those arising from the last term.
Thus no dyadic summation is needed, and we may fix $\rho=1$.

For $\tau\in[\frac{t}{2},t]$, the one-dimensional Gagliardo--Nirenberg
inequality, \eqref{eq:l2upper} \Revision{and~\eqref{eq:bern-low-Linf} give}
\begin{equation}\label{eq:deriv-low}
 \|u\|_{L^2_{x_1}L^\infty_{x_2}}+\|\theta\|_{L^\infty_{x_1}L^2_{x_2}}
 +\sum_{j=0}^2\|\p_2^j\mathcal P_1\theta\|_{L^\infty}
 \le C\eps^{\frac{1}{2}}(1+t)^{-\frac{1}{8}}\|(\p_2u,\p_1\theta)\|_{L^2}^{\frac{1}{2}}.
\end{equation}
For the gradient of $\theta$, \eqref{eq:derivslice} and~\eqref{eq:stability} yield
\begin{equation}\label{eq:deriv-gradient}
 \|\nabla\theta\|_{L^\infty_{x_1}L^2_{x_2}}
 \le C\eps^{\frac{1}{2}}\|(\p_2u,\p_1\theta)\|_{L^2}^{\frac{1}{2}}.
\end{equation}
Applying~\eqref{eq:bern-high} to $u_1$ and~\eqref{eq:bern-low-L2}
to $\p_1\theta$ gives
\begin{equation}\label{eq:deriv-cutoff}
 \sum_{j=0}^1\big(\|\p_2^j\psi\|_{L^2_{x_1}L^\infty_{x_2}}
 +\|\p_2^j\p_1\mathcal P_1\theta\|_{L^2_{x_1}L^\infty_{x_2}}\big)
 \le C\|(\p_2u,\p_1\theta)\|_{L^2}.
\end{equation}
Both $\mathcal P_1$ and $\mathrm I-\mathcal P_1$ are contractions on
$L^\infty_{x_1}L^2_{x_2}$. Thus,~\eqref{eq:deriv-low}--\eqref{eq:deriv-cutoff} and the product rule give
\begin{align*}
 \|u_1\theta\|_{L^2}\le&\thickspace C\eps (1+t)^{-\frac{1}{4}}\|(\p_2u,\p_1\theta)\|_{L^2},\\*
 \|\p_2[\psi(\mathrm I-\mathcal P_1)\theta]\|_{L^2}
 \le&\thickspace C\eps^{\frac{1}{2}}\|(\p_2u,\p_1\theta)\|_{L^2}^{\frac{3}{2}}.
\end{align*}
For the first term in~\eqref{eq:deriv-flux}, \Revision{\eqref{eq:second-rows} and
H\"older's inequality in time with exponents $\frac{4}{3}$ and $4$ give}
\begin{align*}
 &\left\|\int_{\frac{t}{2}}^{t-1}(-i\xi_1\xi_2) K_2(t-\tau)
 \Revision{\mathcal F}\bigl[u_1\theta+\p_2(\psi(\mathrm I-\mathcal P_1)\theta)\bigr](\tau)\dd\tau\right\|_{L^2_\xi}\\
 &+\left\|\int_{\frac{t}{2}}^{t-1}(-i\xi_1^2) K_4(t-\tau)
 \Revision{\mathcal F}\bigl[u_1\theta+\p_2(\psi(\mathrm I-\mathcal P_1)\theta)\bigr](\tau)\dd\tau\right\|_{L^2_\xi}\\
\le& C\int_{\frac{t}{2}}^{t-1}\frac{\|u_1\theta+\p_2[\psi(\mathrm I-\mathcal P_1)\theta]\|_{L^2}}{t-\tau}\dd\tau\\
\le& C\left(\int_1^{\frac{t}{2}}s^{-\frac{4}{3}}\dd s\right)^{\frac{3}{4}}
 \left(\int_{\frac{t}{2}}^t\|u_1\theta+\p_2[\psi(\mathrm I-\mathcal P_1)\theta]\|_{L^2}^4\dd\tau\right)^{\frac{1}{4}}\\
\le& C\Bigl(\eps (1+t)^{-\frac{1}{4}}\sup_{\frac{t}{2}\le s\le t}\|(\p_2u,\p_1\theta)(s)\|_{L^2}^{\frac{1}{2}}
       +\eps^{\frac{1}{2}}\sup_{\frac{t}{2}\le s\le t}\|(\p_2u,\p_1\theta)(s)\|_{L^2}\Bigr)
       \left(\int_{\frac{t}{2}}^t\|(\p_2u,\p_1\theta)\|_{L^2}^2\dd\tau\right)^{\frac{1}{4}}\\*
\le& C\eps\left(\eps (1+t)^{-\frac{3}{4}}+\sup_{\frac{t}{4}\le s\le t}\|(\p_2u,\p_1\theta)(s)\|_{L^2}\right)\Revision{,}
\end{align*}
\Revision{where the last step follows from~\eqref{eq:amean} and Young's inequality.}

For the second term in~\eqref{eq:deriv-flux}, we apply~\eqref{eq:tt}
with $j=2$ to each summand after extending it by zero on $(t-1,t]$.
Plancherel's identity then gives
\begin{align*}
 &\sum_{j=1}^4\Biggl(\left\|\int_{\frac{t}{2}}^{t-1} i\xi_2^2 K_2(t-\tau)\wh{G_j}(\tau)\dd\tau\right\|_{L^2_\xi}
 +\left\|\int_{\frac{t}{2}}^{t-1} i\xi_1\xi_2 K_4(t-\tau)\wh{G_j}(\tau)\dd\tau\right\|_{L^2_\xi}\Biggr)\\*
\le& C\sum_{j=1}^4\left(\int_{\frac{t}{2}}^t\|\p_2G_j(\tau)\|_{L^2}^2\dd\tau\right)^{\frac{1}{2}} .
\end{align*}
For $G_1$ and $G_2$, we pair the $L^2_{x_1}L^\infty_{x_2}$ bounds
in~\eqref{eq:deriv-cutoff} with the Sobolev embedding
$H^1_{x_1}(L^2_{x_2})\hookrightarrow L^\infty_{x_1}L^2_{x_2}$.
For $G_3$ and $G_4$, we use~\eqref{eq:deriv-low} and~\eqref{eq:deriv-gradient},
applying~\eqref{eq:bern-low-L2} also to $u\cdot\nabla\theta$ in $G_4$.
The product rule then gives
\begin{align*}
 \sum_{j=1}^2\|\p_2G_j\|_{L^2}
 &\le C\|(\p_2u,\p_1\theta)\|_{L^2}\|\p_1\theta\|_{H^2},\\*
 \sum_{j=3}^4\|\p_2G_j\|_{L^2}&\le C\eps^{\frac{1}{2}}\|(\p_2u,\p_1\theta)\|_{L^2}^{\frac{1}{2}}
       \big(\|u\cdot\nabla\theta\|_{L^2}+(1+t)^{-\frac{1}{8}}\|\p_2(u\cdot\nabla\theta)\|_{L^2}\big).
\end{align*}
The one-dimensional Gagliardo--Nirenberg inequality in $x_1$,
the Cauchy--Schwarz inequality in time and~\eqref{eq:stability} yield
\[
 \int_{\frac{t}{2}}^t\|\p_2\nabla\theta\|_{L^\infty_{x_1}L^2_{x_2}}^2\dd\tau
 \le C\int_{\frac{t}{2}}^t\|\theta\|_{H^2}\|\p_1\theta\|_{H^2}\dd\tau
 \le C\eps^2(1+t)^{\frac{1}{2}}.
\]
Applying H\"older's inequality in mixed norms to
$\p_2u\cdot\nabla\theta+u\cdot\p_2\nabla\theta$ and using
\eqref{eq:stability}, \eqref{eq:deriv-low}--\eqref{eq:deriv-gradient} and
$H^1_{x_2}\hookrightarrow L^\infty_{x_2}$, we obtain
\begin{align*}
 &\int_{\frac{t}{2}}^t\|\p_2(u\cdot\nabla\theta)(\tau)\|_{L^2}^2\dd\tau\\*
\le& C\eps\sup_{\frac{t}{2}\le s\le t}\|(\p_2u,\p_1\theta)(s)\|_{L^2}
 \int_{\frac{t}{2}}^t\big(\|\p_2u\|_{L^2_{x_1}L^\infty_{x_2}}^2+
 (1+t)^{-\frac{1}{4}}\|\p_2\nabla\theta\|_{L^\infty_{x_1}L^2_{x_2}}^2\big)\dd\tau\\*
\le& C\eps^3(1+t)^{\frac{1}{4}}\sup_{\frac{t}{2}\le s\le t}\|(\p_2u,\p_1\theta)(s)\|_{L^2}.
\end{align*}
These estimates, \eqref{eq:stability}, \eqref{eq:transport-window}
on $[\frac{t}{2},t]$ and Young's inequality yield
\begin{align*}
 &\sum_{j=1}^4\left(\int_{\frac{t}{2}}^t\|\p_2G_j(\tau)\|_{L^2}^2\dd\tau\right)^{\frac{1}{2}}\\*
\le& C\sup_{\frac{t}{2}\le s\le t}\|(\p_2u,\p_1\theta)(s)\|_{L^2}
 \left(\int_{\frac{t}{2}}^t\|\p_1\theta\|_{H^2}^2\dd\tau\right)^{\frac{1}{2}}\\*
 &\quad +C\eps^{\frac{1}{2}}\sup_{\frac{t}{2}\le s\le t}\|(\p_2u,\p_1\theta)(s)\|_{L^2}^{\frac{1}{2}}
 \left(\int_{\frac{t}{2}}^t\big(\|u\cdot\nabla\theta\|_{L^2}^2+
 (1+t)^{-\frac{1}{4}}\|\p_2(u\cdot\nabla\theta)\|_{L^2}^2\big)\dd\tau\right)^{\frac{1}{2}}\\
\le& C(\eps+\eps^2)\sup_{\frac{t}{2}\le s\le t}\|(\p_2u,\p_1\theta)(s)\|_{L^2}
           +C\eps^{\frac{5}{2}}(1+t)^{-\frac{3}{8}}\sup_{\frac{t}{2}\le s\le t}\|(\p_2u,\p_1\theta)(s)\|_{L^2}^{\frac{1}{2}}\\*
\le& C\eps\left(\eps (1+t)^{-\frac{3}{4}}+\sup_{\frac{t}{4}\le s\le t}\|(\p_2u,\p_1\theta)(s)\|_{L^2}\right).
\end{align*}
For the last term in~\eqref{eq:deriv-flux}, we integrate by parts in
time using~\eqref{eq:flux-ibp} with $\rho=1$, taking $j=2$ for $I_3$
and $j=4$ for $J_3$. The resulting integrals have kernels
$\xi_2K_1(t-\tau)$ and $\xi_1K_3(t-\tau)$ and the common source
\[
 \frac{i\xi_1\xi_2}{|\xi|}\Revision{\mathcal F}
 \Bigl[\theta\,\mathcal P_1\theta-\frac{1}{2}(\mathcal P_1\theta)^2\Bigr](\tau).
\]
We extend this source by zero on $(t-1,t]$.
Since $\frac{|\xi_1\xi_2|}{|\xi|}\le|\xi_1|$, \eqref{eq:tt} with $j=1$
and Plancherel's identity bound the sum of the $L^2_\xi$ norms of
the two integrals by
\[
 C\left(\int_{\frac{t}{2}}^{t-1}
 \Bigl\|\p_1\Bigl(\theta\,\mathcal P_1\theta-\frac{1}{2}(\mathcal P_1\theta)^2\Bigr)(\tau)\Bigr\|_{L^2}^2
 \dd\tau\right)^{\frac{1}{2}}.
\]
At $\tau=\frac{t}{2}$, \eqref{eq:first-rows} and Plancherel's identity yield
\begin{align*}
 &\left\|\xi_2^2 K_2\Bigl(\frac{t}{2}\Bigr)
 \Revision{\mathcal F}\Bigl[\theta\,\mathcal P_1\theta-\frac{1}{2}(\mathcal P_1\theta)^2\Bigr]\Bigl(\frac{t}{2}\Bigr)\right\|_{L^2_\xi}+\left\|\xi_1\xi_2 K_4\Bigl(\frac{t}{2}\Bigr)
 \Revision{\mathcal F}\Bigl[\theta\,\mathcal P_1\theta-\frac{1}{2}(\mathcal P_1\theta)^2\Bigr]\Bigl(\frac{t}{2}\Bigr)\right\|_{L^2_\xi}\\
 \le& C(1+t)^{-\frac{1}{2}}
 \left\|\p_2\Bigl(\theta\,\mathcal P_1\theta-\frac{1}{2}(\mathcal P_1\theta)^2\Bigr)\Bigl(\frac{t}{2}\Bigr)\right\|_{L^2}.
\end{align*}
At $\tau=t-1$, \eqref{eq:first-rows} gives no decay in $t$.
Instead, the integral representation of $K_2$ in the proof of
Lemma~\ref{lem:kernel} and~\eqref{eq:contract} give
\[
 |\xi_2K_2(1)|\le\frac{|\xi_1\xi_2|}{|\xi|}
 \int_0^1 e^{-\nu\xi_2^2(1-s)}|K_4(s)|\dd s
 \le |\xi_1|.
\]
Combining this bound with~\eqref{eq:contract} and~\eqref{eq:first-rows} gives
\[
 |\xi_2K_2(1)|+|\xi_1K_4(1)|
 \le C\min\{1,|\xi_1|\}\le C|\xi_1|^{\frac{1}{2}}.
\]
At time $t-1$, the Cauchy--Schwarz inequality in $\xi$ and Plancherel's identity yield
\begin{align*}
 &\left\|\xi_2^2 K_2(1)\Revision{\mathcal F}\Bigl[\theta\,\mathcal P_1\theta-\frac{1}{2}(\mathcal P_1\theta)^2\Bigr]\right\|_{L^2_\xi}^2
 +\left\|\xi_1\xi_2 K_4(1)\Revision{\mathcal F}\Bigl[\theta\,\mathcal P_1\theta-\frac{1}{2}(\mathcal P_1\theta)^2\Bigr]\right\|_{L^2_\xi}^2\\*
 \le& C\int_{\R^2}|\xi_1|\xi_2^2\Bigl|\Revision{\mathcal F}\Bigl[\theta\,\mathcal P_1\theta-\frac{1}{2}(\mathcal P_1\theta)^2\Bigr]\Bigr|^2\dd\xi\\*
 \le& C\Bigl\|\p_1\Bigl(\theta\,\mathcal P_1\theta-\frac{1}{2}(\mathcal P_1\theta)^2\Bigr)\Bigr\|_{L^2}
             \Bigl\|\p_2^2\Bigl(\theta\,\mathcal P_1\theta-\frac{1}{2}(\mathcal P_1\theta)^2\Bigr)\Bigr\|_{L^2}.
\end{align*}
By the product rule,
\[
\begin{aligned}
 \nabla\Bigl(\theta\,\mathcal P_1\theta-\frac{1}{2}(\mathcal P_1\theta)^2\Bigr)
 ={}&(\mathcal P_1\theta)\nabla\theta+[(\mathrm I-\mathcal P_1)\theta]\nabla\mathcal P_1\theta.
\end{aligned}
\]
For $\tau\in[\frac{t}{2},t]$, the vertical Bernstein
inequalities~\eqref{eq:bern-low-L2}--\eqref{eq:bern-low-Linf},
\eqref{eq:deriv-low} and~\eqref{eq:stability} give
\begin{align*}
 \Bigl\|\p_1\Bigl(\theta\,\mathcal P_1\theta-\frac{1}{2}(\mathcal P_1\theta)^2\Bigr)\Bigr\|_{L^2}
 \le&\thickspace C\big(\|\mathcal P_1\theta\|_{L^\infty}
       +\|\theta\|_{L^\infty_{x_1}L^2_{x_2}}\big)\|\p_1\theta\|_{L^2}\\
 \le&\thickspace C\eps^{\frac{1}{2}}(1+t)^{-\frac{1}{8}}\sup_{\frac{t}{2}\le s\le t}\|(\p_2u,\p_1\theta)(s)\|_{L^2}^{\frac{1}{2}}\|\p_1\theta\|_{L^2},\\
\sum_{j=1}^2\Bigl\|\p_2^j\Bigl(\theta\,\mathcal P_1\theta-\frac{1}{2}(\mathcal P_1\theta)^2\Bigr)\Bigr\|_{L^2}
 \le&\thickspace C\|\theta\|_{L^\infty_{x_1}L^2_{x_2}}\|\theta\|_{H^2}\\
 \le&\thickspace C\eps^{\frac{3}{2}}(1+t)^{-\frac{1}{8}}\sup_{\frac{t}{2}\le s\le t}\|(\p_2u,\p_1\theta)(s)\|_{L^2}^{\frac{1}{2}}.
\end{align*}
For the last term in~\eqref{eq:deriv-flux}, the sum of the two $L^2_\xi$ norms is therefore bounded by
\begin{align*}
 &C\eps^{\frac{1}{2}}(1+t)^{-\frac{1}{8}}\sup_{\frac{t}{2}\le s\le t}\|(\p_2u,\p_1\theta)(s)\|_{L^2}^{\frac{1}{2}}
 \left(\int_{\frac{t}{2}}^t\|\p_1\theta(\tau)\|_{L^2}^2\dd\tau\right)^{\frac{1}{2}}\\*
 &+C\eps^{\frac{3}{2}}(1+t)^{-\frac{5}{8}}\sup_{\frac{t}{2}\le s\le t}\|(\p_2u,\p_1\theta)(s)\|_{L^2}^{\frac{1}{2}}
 +C\eps (1+t)^{-\frac{1}{8}}\sup_{\frac{t}{2}\le s\le t}\|(\p_2u,\p_1\theta)(s)\|_{L^2}\\*
\le& C\eps\left(\eps (1+t)^{-\frac{3}{4}}+\sup_{\frac{t}{4}\le s\le t}
             \|(\p_2u,\p_1\theta)(s)\|_{L^2}\right),
\end{align*}
where the last step follows from~\eqref{eq:amean} and Young's inequality.
Together with the estimates for the first two terms in~\eqref{eq:deriv-flux}
and the bound on $[t-1,t]$, this gives
\[
 \|I_3\|_{L^2_\xi}+\|J_3\|_{L^2_\xi}
 \le C\eps\big(\eps (1+t)^{-\frac{3}{4}}+\sup_{\frac{t}{4}\le s\le t}\|(\p_2u,\p_1\theta)(s)\|_{L^2}\big).
\]
By Plancherel's identity and the estimates for the six terms, we have,
for $t\ge4$,
\begin{align*}
 \|(\p_2u,\p_1\theta)(t)\|_{L^2}
 &\le C\sum_{j=1}^3\big(\|I_j\|_{L^2_\xi}+\|J_j\|_{L^2_\xi}\big)\\
 &\le C\eps (1+t)^{-\frac{3}{4}}
       +C\eps\sup_{\frac{t}{4}\le\tau\le t}\|(\p_2u,\p_1\theta)(\tau)\|_{L^2}.
\end{align*}
Fix an integer $S\ge4$. We multiply the preceding inequality by
$(1+t)^{\frac{3}{4}}$ and take the supremum over $4\le t\le S$.
Using the fact that $1+t\le4(1+\tau)$ for
$\frac{t}{4}\le\tau\le t$, together with~\eqref{eq:stability}
on $[0,4]$, we obtain
\[
 \sup_{0\le t\le S}(1+t)^{\frac{3}{4}}
 \|(\p_2u,\p_1\theta)(t)\|_{L^2}
 \le C\eps+C\eps\sup_{0\le t\le S}(1+t)^{\frac{3}{4}}
 \|(\p_2u,\p_1\theta)(t)\|_{L^2}.
\]
Taking $\eps_0$ sufficiently small, we absorb the last term into the
left-hand side. The resulting bound is uniform in $S$, which
proves~\eqref{eq:sharpderivatives}.

\subsubsection{\texorpdfstring{Decay of $\p_1u$ and $\p_2\theta$}
{Decay of the horizontal derivative of velocity and the vertical
derivative of temperature}}

For $t\ge4$, substituting~\eqref{eq:sharpderivatives}
on $\left[\frac{t}{4},t\right]$ into~\eqref{eq:yfinal} yields
\[
 \|\p_1u(t)\|_{L^2}^2
 \le C\eps^2(1+t)^{-1}+C\eps^4(1+t)^{-\frac{5}{4}}
 \le C\eps^2(1+t)^{-1}.
\]
The bound for $\p_2\theta(t)$ follows from~\eqref{eq:short-vertical}
on $[\frac{t}{2},t]$. Together with~\eqref{eq:stability} on $[0,4]$,
these estimates prove~\eqref{eq:upper}.
\subsection{Matching lower bounds for fixed initial data}
\label{sec:decay}
Fix initial data satisfying~\eqref{eq:small} and~\eqref{eq:trace} and write
\[
 m:=\left(\int_{1\le|\xi_2|\le2}
 |\wh\theta_0(0,\xi_2)|^2\,\dd\xi_2
 \right)^{\frac{1}{2}}.
\]
Thus, $0<\eps^2\le\eps_0m$.
On the band $1\le|\xi_2|\le2$, the expansion
\eqref{eq:slow-expansion} in Subsection~\ref{sec:kernel}
shows that the slow eigenvalue vanishes quadratically
as $\xi_1\to0$. We therefore seek lower bounds for the
linear terms $I_1$ and $J_1$ in~\eqref{eq:sixu}--\eqref{eq:sixt}
on the frequency scale $|\xi_1|\approx (1+t)^{-\frac{1}{2}}$
and use~\eqref{eq:strip} to control the nonlinear correction to the temperature.

\subsubsection{\texorpdfstring{Lower bounds for $\theta$ and $\p_1\theta$}{Lower bounds for the temperature and its horizontal derivative}}

Choose $\sigma\in(0,1)$ sufficiently small that
\[
 e^{-\eta\sigma^2}-\frac{\sigma^2}{\nu}\ge\frac{1}{2}.
\]
By the continuity of $\xi_1\mapsto\wh\theta_0(\xi_1,\cdot)$
in $L^2_{\xi_2}$ established in Lemma~\ref{lem:product},
\[
 \inf_{|\xi_1|\le\sigma (1+t)^{-\frac{1}{2}}}
 \|\wh\theta_0(\xi_1,\cdot)\|_{L^2(1\le|\xi_2|\le2)}
 \ge\frac{m}{2}
\]
for all sufficiently large $t$. Consider the frequency region
\[
 \Omega_t=\left\{\xi\in\R^2:
 \frac{\sigma}{2}(1+t)^{-\frac{1}{2}}\le|\xi_1|
 \le\sigma (1+t)^{-\frac{1}{2}},\quad
 1\le|\xi_2|\le2\right\}.
\]
The upper cutoff ensures that $e^{-\eta\xi_1^2t}$
is bounded away from zero, while the lower cutoff
provides the additional factor $(1+t)^{-\frac{1}{2}}$
in the lower bound for $\p_1\theta$.

Since $|\xi|\ge|\xi_2|\ge1$ and $t\xi_1^2\le\frac{t}{1+t}\sigma^2\le\sigma^2$
on $\Omega_t$, it follows from~\eqref{eq:skew},
\eqref{eq:k2vert} and~\eqref{eq:k4heat} that
\[
 K_4(\tau)
 \ge e^{-\eta\xi_1^2\tau}
 -\frac{\tau\xi_1^2}{\nu|\xi|^2\xi_2^2}
 \ge\frac{1}{2},
 \qquad
 |K_3(\tau)|\le\frac{|\xi_1|}{\nu}
\]
for all $0\le\tau\le t$.
The projection of $\Omega_t$ onto the $\xi_1$-axis has
measure $\sigma (1+t)^{-\frac{1}{2}}$.
Integrating in $\xi_1$ and applying~\eqref{eq:slice}
to $u_0$ yields
\begin{align*}
 \|K_4(t)\wh\theta_0\|_{L^2(\Omega_t)}^2
 &\ge \frac{m^2}{16}\sigma (1+t)^{-\frac{1}{2}},\\*
 \|K_3(t)v^\Lin(0)\|_{L^2(\Omega_t)}^2
 &\le C\eps^2
 \int_{|\xi_1|\le\sigma (1+t)^{-\frac{1}{2}}}
 \xi_1^2\dd\xi_1
 \le C\eps^2(1+t)^{-\frac{3}{2}}.
 \end{align*}
Since $\Omega_t\subset\Omega$, the nonlinear error on $\Omega_t$
is at most $C\eps^2(1+t)^{-\frac{1}{4}}$ by~\eqref{eq:strip}.
By~\eqref{eq:trace}, we first choose $\eps_0$ so that
$C\eps^2\le C\eps_0m\le\frac{\sqrt\sigma}{16}m$ and then take $t$
large enough that $C\eps (1+t)^{-\frac{1}{2}}\le\frac{\sqrt\sigma}{16}m$.
By~\eqref{eq:sixt} and the reverse triangle inequality,
\begin{equation}\label{eq:bandlower}
\begin{aligned}[t]
 \|\wh\theta(t)\|_{L^2(\Omega_t)}
 \ge&\thickspace \|K_4(t)\wh\theta_0\|_{L^2(\Omega_t)}
      -\|K_3(t)v^\Lin(0)\|_{L^2(\Omega_t)}
      -\|\wh\theta(t)-\wh{\theta^\Lin}(t)\|_{L^2(\Omega_t)}\\
 \ge&\thickspace (1+t)^{-\frac{1}{4}}
  \left(\frac{\sqrt\sigma}{4}m-C\eps (1+t)^{-\frac{1}{2}}-C\eps^2\right)
 \ge \frac{\sqrt\sigma}{8}m\,(1+t)^{-\frac{1}{4}} .
\end{aligned}
\end{equation}
By Plancherel's identity, \eqref{eq:bandlower} and~\eqref{eq:l2upper}
give, for all sufficiently large $t$,
\[
 \frac{m}{C}(1+t)^{-\frac{1}{4}}
 \le\|\theta(t)\|_{L^2}\le\|(u,\theta)(t)\|_{L^2}
 \le C\eps(1+t)^{-\frac{1}{4}}.
\]
Since $|\xi_1|\ge\frac{\sigma}{2}(1+t)^{-\frac{1}{2}}$ on $\Omega_t$,
\eqref{eq:bandlower} also gives
\[
 C\|\p_1\theta(t)\|_{L^2}
 \ge\|\xi_1\wh\theta(t)\|_{L^2(\Omega_t)}
 \ge\frac{\sigma}{2}(1+t)^{-\frac{1}{2}}\|\wh\theta(t)\|_{L^2(\Omega_t)}
 \ge\frac{\sigma\sqrt\sigma}{16}m\,(1+t)^{-\frac{3}{4}}
\]
for all sufficiently large $t$.
\subsubsection{\texorpdfstring{Lower bound for $\p_2u$}{Lower bound for the vertical derivative of the velocity}}\label{sec:lower}
On $\Omega_t$, the coupling coefficient $\frac{|\xi_1|}{|\xi|}$ is of order
$(1+t)^{-\frac{1}{2}}$. This is the factor relating the velocity and
temperature on the slow mode in Subsection~\ref{sec:linear}. Using the formulas for $K_1$ and $K_2$
in the proof of Lemma~\ref{lem:kernel} together with $K_4(\tau)\ge\frac{1}{2}$
and $|K_3(\tau)|\le C|\xi_1|$ for $0\le\tau\le t$, we obtain,
for $t\ge1$,
\begin{align*}
 |K_2(t)|
 &=\frac{|\xi_1|}{|\xi|}\int_0^t e^{-\nu\xi_2^2(t-\tau)}
        K_4(\tau)\dd\tau
 \ge \frac{|\xi_1|}{2|\xi|}\frac{1-e^{-\nu\xi_2^2t}}{\nu\xi_2^2}
 \ge \frac{1}{C}(1+t)^{-\frac{1}{2}},\\*
 |K_1(t)|
 &\le e^{-\nu t}+\frac{|\xi_1|}{|\xi|}\int_0^t e^{-\nu(t-\tau)}
        |K_3(\tau)|\dd\tau\le C(1+t)^{-1}.
\end{align*}
Since $|v^\Lin(0)|=|\wh u_0|$, the slice estimates for the data
and the reverse triangle inequality give
\begin{align*}
 \|\wh{u^\Lin}(t)\|_{L^2(\Omega_t)}
 \ge&\thickspace \|K_2(t)\wh\theta_0\|_{L^2(\Omega_t)}-\|K_1(t)v^\Lin(0)\|_{L^2(\Omega_t)}\\
 \ge&\thickspace \frac{1}{C}(1+t)^{-\frac{1}{2}}\|\wh\theta_0\|_{L^2(\Omega_t)}
      -C(1+t)^{-1}\|\wh u_0\|_{L^2(\Omega_t)}\\
 \ge&\thickspace (1+t)^{-\frac{3}{4}}\left(\frac{m}{C}-C\eps (1+t)^{-\frac{1}{2}}\right).
\end{align*}
Subtracting the first equation in~\eqref{eq:linear-fourier}
from the first equation in~\eqref{eq:fourier}, we obtain
\[
 (\p_t+\nu\xi_2^2)(v-v^\Lin)
 =\frac{\xi_1}{|\xi|}
 \big(\wh\theta-\wh{\theta^\Lin}\big)+N_1.
\]
Since $v(0)=v^\Lin(0)$, Duhamel's formula gives
\[
 v(t)-v^\Lin(t)
 =\int_0^t e^{-\nu\xi_2^2(t-\tau)}
 \left[
 \frac{\xi_1}{|\xi|}
 \big(\wh\theta(\tau)-\wh{\theta^\Lin}(\tau)\big)
 +N_1(\tau)
 \right]\dd\tau.
\]
For $\xi\in \Omega_t$, we have
\[
 1\le|\xi_2|\le|\xi|\le3,\qquad
 \frac{|\xi_1|}{|\xi|}\le C(1+t)^{-\frac{1}{2}},
 \qquad |\Omega_t|\le C(1+t)^{-\frac{1}{2}}.
\]
It follows from~\eqref{eq:source-pointwise} and~\eqref{eq:l2upper} that
\[
 \|N_1(\tau)\|_{L^2(\Omega_t)}
 \le C|\Omega_t|^{\frac{1}{2}}\|(u,\theta)(\tau)\|_{L^2}^2
 \le C\eps^2(1+t)^{-\frac{1}{4}}(1+\tau)^{-\frac{1}{2}}.
\]
Minkowski's inequality in $L^2(\Omega_t)$, the preceding
estimate and~\eqref{eq:strip} give
\begin{align*}
 \|\wh u(t)-\wh{u^\Lin}(t)\|_{L^2(\Omega_t)}
 =&\thickspace\|v(t)-v^\Lin(t)\|_{L^2(\Omega_t)}\\
 \le&\thickspace C\int_0^t e^{-\nu(t-\tau)}
 \bigg((1+t)^{-\frac{1}{2}}
 \|\wh\theta(\tau)-\wh{\theta^\Lin}(\tau)\|_{L^2(\Omega_t)}
 +\|N_1(\tau)\|_{L^2(\Omega_t)}\bigg)\dd\tau\\
 \le&\thickspace C\eps^2\int_0^t e^{-\nu(t-\tau)}
 \big((1+t)^{-\frac{1}{2}}(1+\tau)^{-\frac{1}{4}}
 +(1+t)^{-\frac{1}{4}}(1+\tau)^{-\frac{1}{2}}\big)\dd\tau\\*
 \le&\thickspace C\eps^2(1+t)^{-\frac{3}{4}},
\end{align*}
where the last inequality follows by splitting the time integral at $\frac{t}{2}$.

Since $|\xi_2|\ge1$ on $\Omega_t$, Plancherel's identity
and the reverse triangle inequality yield
\begin{align*}
 \|\p_2u(t)\|_{L^2}
 &\ge\frac{1}{C}\|\wh u(t)\|_{L^2(\Omega_t)}\\
 &\ge\frac{1}{C}
 \big(\|\wh{u^\Lin}(t)\|_{L^2(\Omega_t)}
 -\|\wh u(t)-\wh{u^\Lin}(t)\|_{L^2(\Omega_t)}\big)\\
 &\ge (1+t)^{-\frac{3}{4}}
 \left(\frac{m}{C}-C\eps (1+t)^{-\frac{1}{2}}
 -C\eps^2\right)\\
 &\ge (1+t)^{-\frac{3}{4}}
 \left(\frac{m}{C}-C\eps (1+t)^{-\frac{1}{2}}
 -C\eps_0m\right),
\end{align*}
where we used~\eqref{eq:trace} in the last inequality.
Taking $\eps_0$ sufficiently small and then $t$
sufficiently large, we conclude that
\[
 \|\p_2u(t)\|_{L^2}\ge cm (1+t)^{-\frac{3}{4}}.
\]
This completes the proof of~\eqref{eq:lower}.

\subsection{Matching lower bounds for \texorpdfstring{$T$}{T}-dependent initial data}
\label{sec:uniform}
To prove~\eqref{eq:uniform}, we localize the initial velocity and
temperature near two different pairs of frequencies.

\subsubsection{Construction of the initial data}
Fix $0<\eps\le\eps_0$ and $T\ge1$. Choose $a\ge2$ such that
$\frac{8}{\eta a^2}\le\frac{1}{4}$.
Let $f,g\in\mathcal S(\R)$ be real-valued functions satisfying
\[
 \|f\|_{L^2}=\|g\|_{L^2}=1,\qquad
 \supp\wh f,\ \supp\wh g
 \subset\left[-\frac{1}{4},\frac{1}{4}\right].
\]
Define
\[
\begin{aligned}
 F_u(x)
 &=\sqrt{2}\,T^{-\frac{9}{4}}
 f(T^{-\frac{1}{2}}x_1)g(T^{-4}x_2)
 \cos(a\sqrt T\,x_1),\\
 F_\theta(x)
 &=\sqrt{2}\,T^{-\frac{9}{4}}
 f(T^{-\frac{1}{2}}x_1)g(T^{-4}x_2)
 \cos\left(T^{-\frac{1}{2}}x_1+T^{\frac{1}{8}}x_2\right).
\end{aligned}
\]
The scaling and modulation properties of the Fourier transform give
\[
 \supp\wh F_u\subset\Omega_u,\qquad
 \supp\wh F_\theta\subset\Omega_\theta,
\]
where
\[
\begin{aligned}
 \Omega_u
 &=\bigcup_\pm
 \left\{\xi\in\R^2:
 |\xi_1\mp a\sqrt T|\le\frac{1}{4\sqrt T},
 \quad
 |\xi_2|\le\frac{1}{4T^4}
 \right\},\\
 \Omega_\theta
 &=\bigcup_\pm
 \left\{\xi\in\R^2:
 |\xi_1\mp T^{-\frac{1}{2}}|\le\frac{1}{4\sqrt T},
 \quad
 |\xi_2\mp T^{\frac{1}{8}}|\le\frac{1}{4T^4}
 \right\}.
\end{aligned}
\]
For sufficiently large $T$, the four rectangles are pairwise
disjoint, with $\Omega_u\subset\Omega^c$ and $\Omega_\theta\subset\Omega$.
By Plancherel's identity and a change of variables, we obtain
\begin{align*}
 \|F_u\|_{L^2}&=\|F_\theta\|_{L^2}=1,\\*
 \|(F_u,F_\theta)\|_{\mix}&\le CT^{\frac{1}{4}},\\*
 \|\nabla F_u\|_{\mix}&\le CT^{\frac{3}{4}}.
\end{align*}
We now take
\[
 u_0=T^{-\frac{3}{2}}(-\p_2F_u,\p_1F_u),
 \qquad
 \theta_0=T^{-\frac{1}{4}}F_\theta.
\]
Clearly, $\nabla\cdot u_0=0$. Since $|\xi|\approx\sqrt T$
on $\Omega_u$ and $|\xi|\approx T^{\frac{1}{8}}$ on $\Omega_\theta$,
we obtain
\begin{align*}
 \|u_0\|_{L^2}
 &\approx T^{-1},
 &\qquad
 \|\theta_0\|_{L^2}
 &=T^{-\frac{1}{4}},\\
 \|(u_0,\theta_0)\|_{H^2}
 &\approx1,
 &\qquad
 \|(u_0,\theta_0)\|_{\mix}
 &\le C.
\end{align*}
Multiplying both components by the same positive constant
of order $\eps$, we normalize the initial data so that
\[
 \|(u_0,\theta_0)\|_{H^2}
 +\|(u_0,\theta_0)\|_{\mix}=\eps.
\]
Consequently,
\[
 \|u_0\|_{L^2}\approx\eps T^{-1},\qquad
 \|\theta_0\|_{L^2}\approx\eps T^{-\frac{1}{4}}.
\]
Since $|\xi_1|\ge\frac{3}{4}T^{-\frac{1}{2}}$ on $\Omega_\theta$,
$\wh\theta_0(0,\cdot)=0$. In particular, these data lie outside
the class~\eqref{eq:trace}.

\subsubsection{Lower bounds on the two frequency sets}
On $\Omega_u$, we have $|\xi_2|\le T^{-4}$ and $|\xi_1|\ge \frac{a\sqrt T}{2}$.
On $\Omega_\theta$, we have $|\xi_1|\le2T^{-\frac{1}{2}}$ and
$|\xi_2|\ge\frac{1}{2}T^{\frac{1}{8}}$. Thus,~\eqref{eq:k1heat} and~\eqref{eq:k4heat} give,
uniformly for $T\le t\le2T$ and all sufficiently large $T$,
\begin{align*}
 K_1(t)\ge&\thickspace e^{-2\nu T^{-7}}-\frac{8}{\eta a^2}
            \ge\frac{1}{2} &&\text{on }\Omega_u,\\
 K_4(t)\ge&\thickspace e^{-8\eta}-CT^{-\frac{1}{2}}
            \ge\frac{1}{2} e^{-8\eta} &&\text{on }\Omega_\theta .
\end{align*}
Since $\Omega_u\cap \Omega_\theta=\varnothing$, the term $K_2\wh\theta_0$ vanishes
on $\Omega_u$, and $K_3v^\Lin(0)$ vanishes on $\Omega_\theta$. Thus,
\[
 \|\wh{u^\Lin}(t)\|_{L^2(\Omega_u)}\ge c\eps T^{-1},\qquad
 \|\wh{\theta^\Lin}(t)\|_{L^2(\Omega_\theta)}\ge c\eps T^{-\frac{1}{4}} .
\]
Since $|\xi|\le C\sqrt T$ on $\Omega_u\cup\Omega_\theta$ and
$|\Omega_u\cup\Omega_\theta|\le CT^{-\frac{9}{2}}$,
\eqref{eq:rough} and~\eqref{eq:l2upper} yield
\[
 \|(\wh u-\wh{u^\Lin},\wh\theta-\wh{\theta^\Lin})(t)\|_{L^2(\Omega_u\cup \Omega_\theta)}
 \le C\eps^2 \sqrt T\,T^{-\frac{9}{4}}
          \int_0^{2T}(1+\tau)^{-\frac{1}{2}}\dd\tau
 \le C\eps^2 T^{-\frac{5}{4}} .
\]
\Revision{The ratio of this error bound to the smaller linear lower bound $c\eps T^{-1}$
is at most $\frac{C}{c}\eps T^{-\frac{1}{4}}$.} Choose $T_0\ge1$ independently of $\eps\in(0,\eps_0]$ so that
the preceding estimates hold for $T\ge T_0$ and $C\eps_0 T_0^{-\frac{1}{4}}\le\frac{c}{2}$.
\Revision{The reverse triangle inequality then gives both lower bounds for the nonlinear
solution with $c$ replaced by $\frac{c}{2}$, uniformly on $[T,2T]$.}
By Plancherel's identity,
\begin{align*}
 \|\p_1u(t)\|_{L^2}
 \ge&\thickspace c\sqrt T\,\|\wh u(t)\|_{L^2(\Omega_u)}
 \ge c\eps T^{-\frac{1}{2}},\\
 \|\p_2\theta(t)\|_{L^2}
 \ge&\thickspace cT^{\frac{1}{8}}\,\|\wh\theta(t)\|_{L^2(\Omega_\theta)}
 \ge c\eps T^{-\frac{1}{8}}.
\end{align*}
This proves~\eqref{eq:uniform}.

We conclude by verifying uniform optimality. Fix any initial data
satisfying~\eqref{eq:small} and~\eqref{eq:trace}.
For~instance, one may take $u_0=0$ and
$\theta_0(x)=\lambda e^{-|x|^2}$ with $\lambda>0$
sufficiently small.
Since~$\|\theta(t)\|_{L^2}\le\nobreak\|(u,\theta)(t)\|_{L^2}$, the lower
bounds~\eqref{eq:lower} rule out any increase in the exponents
in~\eqref{eq:l2upper} and~\eqref{eq:sharpderivatives}.
If either exponent in~\eqref{eq:upper} could be increased by
$\delta>0$ uniformly over the class~\eqref{eq:small}, then taking
$t=T$ in~\eqref{eq:uniform} would give $c\le CT^{-\delta}$
for every sufficiently large $T$, a contradiction.
This completes the proof of Theorem~\ref{thm:main}.

{\bf Acknowledgements}
L. Du is supported by the National Natural Science Foundation of China under Grants 12125102, 12526202, 12671245, \Revision{and} 12631009.

{\bf Declarations}

{\bf Conflict of interest} The authors declare no conflict of interest.

{\bf Data availability} No data \Revision{were} used in this research.

{\bf AI declaration} DeepSeek-V4.1-Flash was used to assist with language editing, consistency checking, and the organization of the manuscript. The authors are responsible for the mathematical content and conclusions of the article.

\begingroup
\linespread{0.97}\selectfont

\endgroup

\end{document}